\documentclass[11pt]{article}
\usepackage[utf8]{inputenc}
\usepackage[T1]{fontenc}
\usepackage{lmodern,amsmath,amssymb,amsthm}
\usepackage[a4paper,margin=1in]{geometry}
\usepackage{authblk,microtype,needspace}
\usepackage{enumitem}
\usepackage{tikz}
\usetikzlibrary{arrows.meta}
\setlist[enumerate]{label=(\alph*),font=\normalfont}
\usepackage[hidelinks]{hyperref}
\hypersetup{pdftitle={Some classes of division rings},pdfauthor={Huynh Viet Khanh},bookmarksnumbered=true,bookmarksdepth=2}

\newtheorem{main}{Theorem}

\newtheorem{lemma}{Lemma}[section]
\newtheorem{theorem}[lemma]{Theorem}
\newtheorem{prop}[lemma]{Proposition}
\newtheorem{corollary}[lemma]{Corollary}
\theoremstyle{definition}
\newtheorem{definition}[lemma]{Definition}
\theoremstyle{remark}
\newtheorem{remark}[lemma]{Remark}
\numberwithin{equation}{section}
\newcommand{\M}{\mathrm M}
\newcommand{\slm}{\mathfrak{sl}}
\newcommand{\GL}{\mathrm{GL}}
\newcommand{\Tr}{\operatorname{Tr}}
\newcommand{\trd}{\operatorname{Trd}}
\newcommand{\rk}{\operatorname{rank}}

\newcommand{\Irr}{\operatorname{Irr}}
\newcommand{\ad}{\operatorname{ad}}
\newcommand{\End}{\operatorname{End}}
\newcommand{\diag}{\operatorname{diag}}
\newcommand{\ord}{\operatorname{ord}}
\newcommand{\perf}{\mathrm{perf}}
\newcommand{\HH}{\mathcal H}
\newcommand{\bD}{\mathcal D}
\newcommand{\U}{\mathcal U}
\newcommand{\coker}{\operatorname{coker}}
\newcommand{\St}{\mathcal T}
\newcommand{\Fr}{\operatorname{Frac}}
\newcommand{\gr}{\operatorname{gr}}
\newcommand{\td}{\operatorname{trdeg}}
\newcommand{\im}{\operatorname{im}}
\newcommand{\red}{\mathrm{red}}
\newcommand{\dd}{\mathrm d}
\newcommand{\id}{\mathrm{id}}
\newcommand{\m}{\mathfrak m}
\newcommand{\D}{\mathcal D}
\newcommand{\R}{\mathcal N}

\newcommand{\kk}{\Omega}
\newcommand{\eqn}[1]{\refstepcounter{equation}\label{#1}\eqno\textnormal{(\theequation)}}
\newcommand{\step}[1]{\par\needspace{3\baselineskip}\smallskip\noindent\textit{#1.}\enspace}

\newcommand{\paperpart}[1]{%
  \par\Needspace{10\baselineskip}\bigskip
  \refstepcounter{part}\addcontentsline{toc}{part}{Part \thepart. #1}%
  \noindent{\Large\bfseries Part \thepart.\enspace #1\par}\nobreak}

\title{Some classes of division rings}

\author{Huynh Viet Khanh}
\affil{Department of Mathematics and Informatics,\\Ho Chi Minh City University of Education, Ho Chi Minh City, Vietnam.\\Email \textbf{\texttt{khanhhv@hcmue.edu.vn}}.}
\date{}

\begin{document}
\maketitle
\vspace{-2.3em}

\begin{abstract}
Every weakly locally finite division ring countably generated over its center is locally finite-dimensional on both sides over a maximal subfield. For division rings of fractions of quantum tori at roots of unity we characterize Stewart's condition in terms of the commutation factors. In every characteristic we construct a weakly locally finite division ring failing Stewart's condition, settling a conjecture of Hai and Khanh. The least number of generators over the center for such a ring is $\aleph_1$.

We also construct counterexamples to the Kurosh problem in every characteristic. Let $d>2$ be an integer and $\ell$ a prime. In characteristic zero and in each prime characteristic not dividing $d\ell$, there is a countable division ring $D$ algebraic and infinite-dimensional over its perfect center $F$. We have $D=F[x,y]$, where $x,y$ are conjugate with common minimal polynomial $T^d-\alpha$. For each $z\in D$, $[F(z):F]$ divides $d\ell^a$ for some $a\ge0$. If $d$ is a power of $\ell$, we may require every finite extension of $F$ to have degree a power of $\ell$. The two examples may be chosen with the same center.
\end{abstract}



\setlength{\abovedisplayskip}{8pt plus 2pt minus 2pt}
\setlength{\belowdisplayskip}{8pt plus 2pt minus 2pt}
\setlength{\abovedisplayshortskip}{3pt plus 1pt}
\setlength{\belowdisplayshortskip}{5pt plus 1pt}

\section{Introduction}\label{intro}

Let $D$ be a division ring with center $F$. For a division subring $K$ of $D$ and $S\subseteq D$, write $K[S]$ and $K(S)$ for the subring and the division subring of $D$ generated by $K\cup S$, respectively. We write $D^\times$ for the multiplicative group of $D$ and $C_D(S)$ for the centralizer of $S$ in $D$. Recall that $D$ is \emph{centrally finite} if $[D:F]<\infty$ and \emph{locally finite} if $[F(S):F]<\infty$ for every finite $S\subseteq D$.

In his thesis and subsequent papers \cite{StewartThesis,Stewart1987a,Stewart1987b,Stewart1987c}, Stewart considered division rings $D$ with a subfield $E$, not necessarily central, such that $[E(S):E]_{\ell}<\infty$ for every finite $S\subseteq D$. Following Hai and Khanh \cite{HaiKhanh}, we call such rings \emph{Stewart's division rings}. In the terminology of Deo, Bien and Hai \cite{DeoBienHai}, $D$ is \emph{weakly locally finite} if the division subring generated by each finite $S\subseteq D$ is centrally finite.

The inclusions and equalities below follow from the definitions, \cite[Theorem~3]{HaiKhanh} and \cite[Theorem~5]{DeoBienHai} (see also \cite[Propositions~1.1.9 and~1.1.11]{Thesis}).
$$
\begin{tikzpicture}[baseline=(L.base),
    inc/.style={-{Stealth[length=4.8pt,width=3.5pt]}},
    every node/.style={inner sep=3pt}, every label/.style={font=\small,inner sep=1pt}]
  \node[label=below:centrally finite] (C) at (0,0) {$\mathcal C$};
  \node[label=below:locally finite] (L) at (8em,0) {$\mathcal L$};
  \node[label=above:Stewart's division rings] (S) at (17em,1.65em) {$\mathcal S$};
  \node[label=above:weakly locally finite] (W) at (29em,1.65em) {$\mathcal W$};
  \node[label=below:algebraic over the center] (A) at (17em,-1.65em) {$\mathcal A$};
  \draw[inc] (C) -- (L);
  \draw[inc] (L) -- (S);
  \draw[inc] (S) -- (W);
  \draw[inc] (L) -- (A);
  \node at (29em,-1.65em) {$\mathcal L=\mathcal A\cap\mathcal W=\mathcal A\cap\mathcal S.$};
\end{tikzpicture}
\eqn{classes}
$$
By Corollary~\ref{cor:common}, each arrow represents a proper inclusion in every characteristic.

Hai and Khanh conjectured in \cite[Conjecture~1]{HaiKhanh} that $\mathcal S\ne\mathcal W$. The local form of the Kurosh problem asks whether $\mathcal A=\mathcal L$. In view of \eqref{classes}, these questions concern the existence of division rings in $\mathcal W\setminus\mathcal S$ and $\mathcal A\setminus\mathcal W$, respectively.

\step{Stewart's condition}
The centers of the members of a chain of division rings commute pairwise, although they need not form a chain. We use the field they generate to choose a maximal subfield of the union.

\begin{main}\label{thm:maxchain}
Let $D=\bigcup_{i\in I}D_i$, where the $D_i$ form an ascending chain of centrally finite division rings with centers $Z_i$. Let $E$ be the field generated by the $Z_i$. Then $D$ is locally finite-dimensional over $E$ on both sides. Moreover, $E$ is contained in a maximal subfield $M$ of $D$ such that
$$
 [M(D_i):M]_\ell=[M(D_i):M]_r=\sqrt{[D_i:Z_i]}
 \qquad\text{for all }i\in I .
$$
\end{main}

If $D=K(s_1,s_2,\ldots)\in\mathcal W$ for a subfield $K\subseteq F$, each $D_n=K(s_1,\ldots,s_n)$ is centrally finite by Corollary~\ref{cor:subring}. Thus $D\in\mathcal S$ by Theorem~\ref{thm:maxchain}. The following result shows that the countability hypothesis cannot be omitted.

\begin{main}\label{thm:intro-example}
In every characteristic there is a weakly locally finite division ring $D$ of cardinality $\aleph_1$ which is not locally finite-dimensional over any subfield. The least cardinality of a generating set for $D$ over $Z(D)$ is $\aleph_1$. One can choose a generating family $(x_s)_{s\in I}$ of this cardinality such that, for each subfield $E$ of $D$, the powers of $x_s$ are linearly independent over $E$ on both sides for all but countably many $s$.
\end{main}

For Theorem~\ref{thm:intro-example} we use the division ring of fractions $D_q$ of a quantum torus with $x_ix_j=q_{ij}x_jx_i$, where the $q_{ij}$ are roots of unity. According to Theorem~\ref{thm:criterion}, $D_q\in\mathcal S$ if and only if there are positive integers $N_i$ with $q_{ij}^{N_iN_j}=1$ for all $i,j$. In \S\ref{sec:example} we construct two families for which no such integers exist. In the second family one can prescribe the countable center, provided it contains primitive $r^n$th roots of unity for every $n\ge1$ for some prime $r$ distinct from the characteristic.

\step{Algebraic division rings}
For a subfield $k$ of $F$, Kurosh asked in \cite[p.~240, Problem~(K)]{Kurosh} whether $[D:k]<\infty$ if $D$ is algebraic over $k$ and finitely generated as a $k$-algebra. In characteristic zero OpenAI proposed the following counterexample.

\begin{main}[OpenAI {\cite[Theorem~1.1]{OpenAI}}]\label{thm:openai}
There is a countable division ring $D$ with center $F$ of characteristic zero such that $D=F[x,y]$ for some $x,y\in D$ and
$$
 [D:F]=\infty\qquad\text{and}\qquad [F(z):F]<\infty\quad\text{for every }z\in D .
$$
\end{main}

We require $x,y$ to be conjugate and prescribe their common minimal polynomial up to its constant term. Write $\Irr_F(z)$ for the minimal polynomial of $z$ over $F$.

\begin{main}\label{thD}
Let $d>2$ be an integer and $\ell$ a prime. For $p=0$ or any prime $p\nmid d\ell$, there is a countable division ring $D$ of characteristic $p$ with perfect center $F$ containing all roots of unity. For some conjugate elements $x,y\in D$ and $\alpha\in F^\times$,
$$
 D=F[x,y],\qquad [D:F]=\infty\quad\text{and}\quad
 \operatorname{Irr}_F(x)=\operatorname{Irr}_F(y)=T^d-\alpha .
$$
For each $z\in D$, $[F(z):F]\mid d\ell^{a(z)}$ for some $a(z)\in\mathbb Z_{\ge0}$.
If $d$ is a power of $\ell$, one may choose $F$ so that $[E:F]$ is a power of $\ell$ for every finite extension $E/F$.
\end{main}

Take $(d,\ell)=(3,3)$ if $p\ne3$ and $(d,\ell)=(4,2)$ if $p=3$. Then $D$ is algebraic over $F$, whereas $[F(x,y):F]=\infty$. Hence $D\in\mathcal A\setminus\mathcal W$ by \eqref{classes}. Thus, in every characteristic, Theorem~\ref{thD} answers both finiteness questions in the negative. It also answers affirmatively the existence questions posed by Zelmanov in \cite[pp.~1190--1191, Problems~7 and~8]{Zelmanov}.

Suppose $p>0$ and $z^{p^j}\in F$. As $F$ is perfect, $z^{p^j}=b^{p^j}$ for some $b\in F$. Then $(z-b)^{p^j}=0$, so $z=b$. Hence $D$ cannot be the central localization considered in \cite[p.~1191, Problem~9]{Zelmanov}, for then each Lie generator, having a central $p$-power, would be central.

The bound $d>2$ is sharp. Indeed, if $x,y$ satisfy a common monic quadratic over $F$ and $D=F[x,y]$, then $[D:F]\le4$ by Proposition~\ref{prop:quadratic}.

\step{The number of generators}
For a class $\mathcal X$ of division rings and a field $F$, let $\nu_F(\mathcal X)$ be the least cardinality of a set $S$ for which some $D\in\mathcal X$ has $Z(D)=F$ and $D=F(S)$, whenever such a $D$ exists. The following consequence of the two constructions will be proved at the end of \S\ref{sec:construction}.

\begin{corollary}\label{cor:common}
Let $p$ be zero or a prime and let $\ell$ be a prime distinct from $p$. There is a countable perfect field $F$ of characteristic $p$ containing all roots of unity for which
$$
 \nu_F(\mathcal L\setminus\mathcal C)=\nu_F(\mathcal S\setminus\mathcal L)=\aleph_0,\qquad
 \nu_F(\mathcal W\setminus\mathcal S)=\aleph_1
 \quad\text{and}\quad \nu_F(\mathcal A\setminus\mathcal W)=2 .
$$
Moreover, $F$ may be chosen so that every finite extension of $F$ has degree a power of $\ell$.
\end{corollary}

The author has not independently verified all the arguments in OpenAI's proposed counterexample \cite{OpenAI}. Some of these arguments rely on tools outside his area of expertise. He wrote this paper with the aid of AI to answer a question he first asked himself while working on his doctoral thesis and to seek a different, more algebraic approach to the Kurosh problem.

\paperpart{Weak local finiteness and Stewart's condition}

\section{Chains of division rings}\label{sec:countable}

We first compute dimensions over the field generated by the centers of a chain of division rings.

\begin{lemma}\label{lem:scalar}
Let $\Delta$ be a division subring of a ring $R$, with $Z=Z(\Delta)$, and let $K$ be a field with $Z\subseteq K\subseteq C_R(\Delta)$. Multiplication induces an isomorphism
$$
\textstyle \Delta\otimes_Z K \ \xrightarrow{\ \sim\ }\ \Delta K
   =\{\sum_i d_i c_i\mid d_i\in\Delta,\ c_i\in K\}.
$$
We have $Z(\Delta K)=K$. If $R$ is a domain and $[\Delta:Z]<\infty$, then $\Delta K$ is a division ring of dimension $[\Delta:Z]$ over $K$.
\end{lemma}

\begin{proof}
As $K\subseteq C_R(\Delta)$, the map $d\otimes c\mapsto dc$ is a ring epimorphism. According to Lam \cite[(15.1)]{Lam}, $\Delta\otimes_Z K$ is simple with center $K$, so the kernel is zero. If $R$ is a domain and $[\Delta:Z]<\infty$, then $[\Delta K:K]=[\Delta:Z]$, so $\Delta K$ is a division ring.
\end{proof}

\begin{corollary}\label{cor:subring}
Every division subring $\Delta$ of a centrally finite division ring $\Lambda$ is centrally finite, and $[\Delta:Z(\Delta)]$ divides $[\Lambda:Z(\Lambda)]$. If $D\in\mathcal{W}$ and $K\subseteq Z(D)$ is a subfield, then $K(S)$ is centrally finite for every finite $S\subseteq D$.
\end{corollary}

\begin{proof}
Put $L=Z(\Lambda)(Z(\Delta))$. By Lemma~\ref{lem:scalar}, $[\Delta:Z(\Delta)]=\dim_L(\Delta L)\le[\Lambda:L]_\ell<\infty$. Hence $\Delta L$ is a division ring and
$$
[\Lambda:Z(\Lambda)]=[\Lambda:\Delta L]_\ell\,[\Delta:Z(\Delta)]\,[L:Z(\Lambda)].
$$
Compare the divisibility theorem of Bergman and Small for PI-domains, as stated in \cite[Theorem~7.3.3(ii)]{Cohn}.

Now let $D\in\mathcal W$, let $\Delta$ be generated by $S$ as a division ring and put $L=K(Z(\Delta))$. By Lemma~\ref{lem:scalar}, $K(S)=\Delta L$ and $[K(S):L]=[\Delta:Z(\Delta)]<\infty$.
\end{proof}

If $D\in\mathcal A\cap\mathcal W$ and $S\subseteq D$ is finite, put $\Delta=F(S)$ and $n=[\Delta:Z(\Delta)]$. By Corollary~\ref{cor:subring}, $n<\infty$. In the regular representation $\Delta\hookrightarrow\M_n(Z(\Delta))$, the entries of the matrices of the elements of $S$ generate a finite extension $L/F$ since $Z(\Delta)$ is algebraic over $F$. Hence $[F[S]:F]\le n^2[L:F]$, so $F[S]=\Delta$ and $D\in\mathcal L$.

Suppose $D$ satisfies Stewart's condition over $E$ and $S\subseteq D$ is finite. It follows from \cite[Proposition~3.1.4]{Cohn}, applied to $E(S)^{\mathrm{op}}$, that $E(S)$ is centrally finite and $[E(S):E]_\ell=[E(S):E]_r$. Thus $\mathcal S\subseteq\mathcal W$ by Corollary~\ref{cor:subring}.

\begin{theorem}\label{thm:chain}
Let $D=\bigcup_{i\in I}D_i$, where $(D_i)_{i\in I}$ is an increasing chain of centrally finite division subrings with centers $Z_i$. Let $E$ be generated by all the $Z_j$ and $K_i$ by those with $j\ge i$. Then $E$ is a subfield of $D$ and
$$
E(D_i)=D_iK_i
\qquad\text{and}\qquad
[E(D_i):E]_{\ell}=[E(D_i):E]_{r}=\tfrac{[D_i:Z_i]}{[E:K_i]}.
$$
In particular, $D$ is locally finite-dimensional over $E$.
\end{theorem}

\begin{proof}
For $j\ge i$, $Z_j\subseteq C_D(D_i)$. Thus the $Z_j$ commute pairwise and $Z_i\subseteq K_i\subseteq C_D(D_i)$. Since $Z_j\subseteq D_i$ for $j<i$, Lemma~\ref{lem:scalar} shows that $E(D_i)=D_iK_i$ and $Z(D_iK_i)=K_i$. Thus for $\nu=\ell,r$,
$$
 [E(D_i):E]_\nu\,[E:K_i]=[D_iK_i:K_i]=[D_i:Z_i].
$$
Every finite subset of $D$ lies in some $D_i$.
\end{proof}

\begin{proof}[Proof of Theorem~\ref{thm:maxchain}]
Let $E$ and $K_i$ be as in Theorem~\ref{thm:chain}. By that theorem $D$ is locally finite-dimensional over $E$ on both sides. Put $r_i=\sqrt{[D_i:Z_i]}$ and $A_i=E(D_i)$, so $Z(A_i)=K_i$ and $[A_i:K_i]=r_i^2$. For $i\le j$, $K_j\subseteq K_i$ and $r_i^2[K_i:K_j]=[A_i:K_j]\le r_j^2$. Thus $r_i=r_j$ implies $A_i=A_j$. Since the $r_i$ are positive integers, we may list the distinct $A_i$ by increasing degree as $A_1,A_2,\ldots$, repeating the last if necessary. Relabel their centers and degrees accordingly and set $A_0=K_0=E$, $r_0=1$.

For $n\ge0$ choose a maximal subfield $B_n$ of $C=C_{A_{n+1}}(A_n)$. We have $K_{n+1}\subseteq K_n\subseteq Z(C)\subseteq B_n$. Hence $[A_nB_n:B_n]=r_n^2$ by Lemma~\ref{lem:scalar}. Since $C_{A_{n+1}}(A_nB_n)=C_C(B_n)=B_n$, the centralizer theorem in \cite[(15.4)]{Lam} implies that
$$
r_{n+1}^2=[A_nB_n:K_{n+1}][B_n:K_{n+1}]=r_n^2[B_n:K_{n+1}]^2 .
$$
For $i<j$ we have $B_i\subseteq A_j$, so the $B_j$ commute pairwise. Let $T_n$ be the field generated by the $B_j$ with $j\ge n$. Then $E=K_0\subseteq B_0\subseteq M=T_0$. As $K_{n+1}\subseteq T_{n+1}\subseteq C_D(A_{n+1})$, the isomorphism $A_{n+1}\otimes_{K_{n+1}}T_{n+1}\simeq A_{n+1}T_{n+1}$ of Lemma~\ref{lem:scalar} restricts to $B_n\otimes_{K_{n+1}}T_{n+1}\simeq B_nT_{n+1}=T_n$. Thus
$$
[T_n:T_{n+1}]=[B_n:K_{n+1}]=r_{n+1}/r_n .
$$
Consequently $[M:T_n]=\prod_{j<n}(r_{j+1}/r_j)=r_n$. Since $B_j\subseteq A_n$ for $j<n$, $M(A_n)=A_nT_n$ has center $T_n$ and degree $r_n$ by Lemma~\ref{lem:scalar}. In view of \cite[(15.8)]{Lam}, $M$ is a maximal subfield of $M(A_n)$, so $[M(A_n):M]_\ell=[M(A_n):M]_r=r_n$ and $C_{M(A_n)}(M)=M$. Hence $C_D(M)=\bigcup_n C_{M(A_n)}(M)=M$. Returning to the original indices, we have $M(D_i)=M(A_i)$ since $E\subseteq M$.
\end{proof}

\begin{corollary}\label{thm:intro-countable}
Let $D=K(s_1,s_2,\ldots)$ be weakly locally finite, where $K$ is a subfield of $Z(D)$. Put $D_n=K(s_1,\ldots,s_n)$ and $Z_n=Z(D_n)$. Then $D$ is locally finite-dimensional on both sides over the field $E$ generated by the $Z_n$. Moreover, $E$ is contained in a maximal subfield $M$ of $D$ such that
$$
[M(D_n):M]_\ell=[M(D_n):M]_r=\sqrt{[D_n:Z_n]}\qquad\text{for all }n\ge1.
$$
\end{corollary}

\begin{proof}
By Corollary~\ref{cor:subring}, $[D_n:Z_n]<\infty$ for all $n$. Apply Theorem~\ref{thm:maxchain} to $D=\bigcup_n D_n$.
\end{proof}

Theorems~\ref{thm:chain} and~\ref{thm:maxchain} apply, in particular, to the increasing unions constructed by Deo, Bien and Hai \cite[\S3]{DeoBienHai} and by McConnell and Wadsworth \cite[\S3]{McConnellWadsworth}. For chains of locally finite division rings we shall use the following observation.

\begin{lemma}\label{lem:test}
A division ring $D$ is locally finite if and only if every countable subset of $D$ is contained in a locally finite division subring of $D$.
\end{lemma}

\begin{proof}
Only sufficiency needs proof. Suppose $[F(S):F]=\infty$ for some finite $S\subseteq D$, where $F=Z(D)$. Then $[F[S]:F]=\infty$, for otherwise $F[S]=F(S)$. Choose $F$-linearly independent words $w_1,w_2,\ldots$ in $S$.

As shown in \cite[(15.3)]{Lam}, $D\otimes_F D^{\rm op}$ acts densely on $D_F$. Thus for each $m\ge1$ there are maps
$$
 \textstyle T_{mj}(z)=\sum_r a_{mjr}zb_{mjr}\qquad\text{with}\qquad
 T_{mj}(w_i)=\delta_{ij}\quad\text{for }1\le i,j\le m.
$$
Let $B$ be a locally finite division subring containing $S$ and the countably many coefficients $a_{mjr},b_{mjr}$. Since each $T_{mj}|_B$ is $Z(B)$-linear, $[Z(B)(S):Z(B)]\ge m$ for every $m$, a contradiction.
\end{proof}

\begin{corollary}\label{cor:cofinal}
If a chain of locally finite division rings has no countable cofinal subchain, its union is locally finite.
\end{corollary}

\begin{proof}
If $S=\{s_1,s_2,\ldots\}\subseteq\bigcup_iD_i$, choose $i_n$ with $s_n\in D_{i_n}$. Since $\{D_{i_n}\}$ is not cofinal, $S\subseteq D_j$ for some $j$. Apply Lemma~\ref{lem:test}.
\end{proof}

\section{Division rings of fractions of quantum tori}\label{sec:torus}

Let $k$ be a field, $I$ a totally ordered set, and $q_{ij}\in k^\times$ roots of unity with $q_{ii}=1$ and $q_{ji}=q_{ij}^{-1}$. On $\Gamma=\bigoplus_{i\in I}\mathbb{Z}\varepsilon_i$ take the bimultiplicative map $\sigma\colon\Gamma\times\Gamma\to k^\times$ given by
$$
\sigma(\varepsilon_i,\varepsilon_j)=q_{ij}\quad\text{if }i>j
\qquad\text{and}\qquad
\sigma(\varepsilon_i,\varepsilon_j)=1\quad\text{if }i\le j.
$$
The corresponding quantum torus is
$$
\textstyle A=\bigoplus_{\gamma\in\Gamma}kx^\gamma,\qquad\text{with}\qquad
x^\gamma x^\delta=\sigma(\gamma,\delta)x^{\gamma+\delta}.
$$
Since $\sigma$ is bimultiplicative, this product is associative. Each $x^\gamma$ is a unit. With $x_i=x^{\varepsilon_i}$ and $\rho(\gamma,\delta)=\sigma(\gamma,\delta)/\sigma(\delta,\gamma)$, we have
$$
x^\gamma x^\delta=\rho(\gamma,\delta)x^\delta x^\gamma
\qquad\text{and}\qquad x_i^a x_j^b=q_{ij}^{ab}x_j^b x_i^a\quad\text{for }a,b\in\mathbb{Z}.
\eqn{eq:rho}
$$
We write $\rho(U,V)=1$ if $\rho(\gamma,\delta)=1$ for all $\gamma\in U$ and $\delta\in V$, and similarly for $\rho(\gamma,V)=1$. For $J\subseteq I$ let $\Gamma_J=\bigoplus_{j\in J}\mathbb{Z}\varepsilon_j$ and $A_J=\bigoplus_{\gamma\in\Gamma_J}kx^\gamma$.

\step{Fractions and monomials}
Let $H=\{cx^\gamma\mid c\in k^\times,\ \gamma\in\Gamma\}$. Order $\Gamma$ by the sign of the last nonzero coefficient and denote the least term of $0\ne a\in A$ by $\lambda(a)$. Since $\lambda(ab)=\lambda(a)\lambda(b)$ for nonzero $a,b$, $A$ is a domain.

\begin{lemma}\label{lem:D}
The ring $A$ is a left and right Ore domain. For each finite $J\subseteq I$, the division ring of fractions $D_J$ of $A_J$ is centrally finite. The division ring of fractions $D_q$ of $A$ is the directed union of the $D_J$. In particular, $D_q\in\mathcal{W}$.
\end{lemma}

\begin{proof}
For finite $J$ take a common multiple $N>0$ of the orders of the $q_{ij}$ with $i,j\in J$. Then $A_J$ is free of rank $N^{|J|}$ over $T_J=k[x_j^{\pm N}\mid j\in J]\subseteq Z(A_J)$. Thus $D_J=A_J\otimes_{T_J}\operatorname{Frac}T_J$ is a finite-dimensional domain over $\operatorname{Frac}T_J$, hence a division ring. For $0\ne a\in A_J$ write $a^{-1}=bc^{-1}$ with $b\in A_J$, $0\ne c\in T_J$. Then $ab=ba=c$, so $a(bd)=cd=(db)a\ne0$ for every $0\ne d\in A_J$. As observed in the proof of \cite[1.4.3]{SW}, the Ore conditions are local. Hence both hold in $A=\bigcup_J A_J$. By Corollary~\ref{cor:subring}, $D_q=\bigcup_J D_J\in\mathcal W$.
\end{proof}

\begin{lemma}\label{lem:valuation}
The initial term extends to a homomorphism $\lambda\colon D_q^\times\to H$. Its exponent $v$, extended by $v(0)=\infty$, is a valuation. For a division subring $E\subseteq D_q$ put $\Lambda=v(E^\times)$. If $E$ is commutative, $\rho(\Lambda,\Lambda)=1$. Elements with values in distinct cosets of $\Lambda$ are independent over $E$ on both sides. Thus for every division subring $\Delta$ containing $E$,
$$
[v(\Delta^\times):v(E^\times)]\le\min\{[\Delta:E]_\ell,[\Delta:E]_r\}.
\eqn{eq:index}
$$
\end{lemma}

\begin{proof}
For $0\ne a\in A_J$ and $0\ne c\in T_J$ put $\lambda(ac^{-1})=\lambda(a)\lambda(c)^{-1}$. On clearing central denominators we see that $\lambda$ is well defined and multiplicative and that $v(s+t)\ge\min\{v(s),v(t)\}$. Since $\lambda(ab^{-1})=\lambda(a)\lambda(b)^{-1}$ for $a,b\in A_J\setminus\{0\}$, the maps agree on overlaps.

If $E$ is commutative, so is $\lambda(E^\times)$, whence $\rho(\Lambda,\Lambda)=1$ by \eqref{eq:rho}. In general, take $v(s_i)$ distinct modulo $\Lambda$ and $c_i\in E^\times$. Since the minimum is attained just once,
$$
 \textstyle v(\sum_i c_is_i)=\min_i\{v(c_i)+v(s_i)\}=v(\sum_i s_ic_i)<\infty.
$$
Thus the $s_i$ are independent over $E$ on both sides, from which \eqref{eq:index} follows. Compare the fundamental inequality as stated by Tignol and Wadsworth in \cite[Proposition~1.3]{TW}.
\end{proof}

\step{The two finiteness conditions}
We now characterize the two classes $\mathcal S$ and $\mathcal L$ for $D_q$.

\begin{theorem}\label{thm:criterion}
Let $D=D_q$ and $F=Z(D)$. The following conditions are equivalent.
\begin{enumerate}[leftmargin=*,nosep,label=(\roman*)]
\item $D\in\mathcal{S}$.
\item There are positive integers $N_i$ such that $q_{ij}^{N_iN_j}=1$ for all $i,j\in I$.
\item There is an abelian normal subgroup $U$ of $H$ with $H/U$ locally finite.
\item There is a subfield $E\subseteq D$ over which the powers of each $x_i$ are left linearly dependent.
\item There is a maximal subfield $M$ generated over $k$ by monomials such that $D$ is locally finite-dimensional over $M$ on both sides.
\item $D$ is the union of an ascending sequence of locally finite division subrings.
\item $D$ is the union of a chain of locally finite division subrings.
\end{enumerate}
Moreover, $D\in\mathcal{L}$ if and only if for each $i$ there is an $M_i>0$ with $q_{ij}^{M_i}=1$ for all $j$.
\end{theorem}

In (vi) and (vii) local finiteness is taken over the center of each subring. If $D\notin\mathcal L$, every chain in (vii) has a countable cofinal subchain by Corollary~\ref{cor:cofinal}. To prove the theorem we compare dimensions over a subfield of $D_q$ with indices of subgroups of $\Gamma$.

For a subfield $E$ put $\Lambda=v(E^\times)$ and let $n_i$ be the order of $\varepsilon_i+\Lambda$ in $\Gamma/\Lambda$, possibly infinite. If the powers of $x_i$ satisfy a nontrivial relation of degree $d_i$ over $E$ on either side, two of them have values in the same coset by Lemma~\ref{lem:valuation}. Hence $n_i\le d_i$. Since $\rho(\Lambda,\Lambda)=1$,
$$
q_{ij}^{n_i n_j}=\rho(n_i\varepsilon_i,n_j\varepsilon_j)=1
\qquad\text{whenever } n_i,n_j<\infty.
\eqn{eq:orders}
$$

Conversely, for any $\Lambda\le\Gamma$ with $\rho(\Lambda,\Lambda)=1$, the field $E_\Lambda=k(x^\lambda\mid\lambda\in\Lambda)$ has value group $\Lambda$ by taking fractions. For finite $J$ with $[\Lambda+\Gamma_J:\Lambda]<\infty$,
$$
[E_\Lambda(D_J):E_\Lambda]_\ell=[E_\Lambda(D_J):E_\Lambda]_r
=[\Lambda+\Gamma_J:\Lambda].
\eqn{eq:monodim}
$$
Indeed, let $T$ be a transversal of $\Lambda$ in $\Lambda+\Gamma_J$. As the $x^t$ normalize $E_\Lambda$, $B=\bigoplus_{t\in T}E_\Lambda x^t=\bigoplus_{t\in T}x^tE_\Lambda$ is a ring, the sums being direct by Lemma~\ref{lem:valuation}. For $0\ne b\in B$, $\dim_{E_\Lambda}Bb=\dim_{E_\Lambda}B<\infty$ on the left, so $Bb=B$. Hence $B=E_\Lambda(D_J)$.

For $\Lambda\le\Gamma$ put $\Lambda^\perp=\{\gamma\in\Gamma\mid\rho(\gamma,\Lambda)=1\}$. We call $\Lambda$ isotropic if $\Lambda\subseteq\Lambda^\perp$. Since $\rho$ is alternating, an isotropic subgroup $\Lambda$ is maximal isotropic if and only if $\Lambda=\Lambda^\perp$.

\begin{prop}\label{prop:cent}
For $R=\Gamma^\perp$ we have
$$
F=Z(D_q)=E_R\qquad\text{and}\qquad v(F^\times)=R.
\eqn{eq:torcenter}
$$
If $\Lambda$ is maximal isotropic, then $E_\Lambda$ is a maximal subfield of $D_q$.
\end{prop}

\begin{proof}
Take $U=\Gamma$ for the first assertion and $U=\Lambda$ for the second. Put $V=U^\perp$. In either case $V$ is isotropic. For $\Delta=C_{D_q}(\{x^u\mid u\in U\})$ we have
$$
 E_V\subseteq\Delta\qquad\text{and}\qquad V\subseteq v(\Delta^\times)\subseteq U^\perp=V,
$$
since $\lambda(z)$ commutes with each $x^u$ for $z\in\Delta^\times$. For a transversal $T$ of $V$ in $\Gamma$ write $zb=a$, where $a=\sum_{t\in T}a_tx^t$, $b=\sum_{t\in T}b_tx^t\ne0$ and $a_t,b_t\in E_V$. Then
$$
 \textstyle \sum_{t\in T}(zb_t-a_t)x^t=0,\qquad\text{so}\qquad
 z=a_tb_t^{-1}\quad\text{whenever }b_t\ne0
$$
by Lemma~\ref{lem:valuation}. Thus $\Delta=E_V$ in both cases.
\end{proof}

\step{The choice of a maximal subfield}
For finite $J\subseteq I$ write $X_J=\{x_j\mid j\in J\}$. A subfield $E$ over which $D_q$ is locally finite-dimensional need not contain $k$. We compare $E(X_J)$ with the corresponding division ring over a maximal subfield containing $k$.

\begin{prop}\label{prop:replacement}
Suppose $D_q$ satisfies Stewart's condition over $E$. There is a maximal subfield $M$ generated over $k$ by monomials such that for every finite $J\subseteq I$,
$$
 [M(D_J):M]_\ell=[M(D_J):M]_r\le
 \min\{[E(X_J):E]_\ell,[E(X_J):E]_r\}.
$$
If $E$ is generated over $k$ by monomials, we may take $M\supseteq E$.
\end{prop}

\begin{proof}
By Lemma~\ref{lem:valuation}, $\Lambda_0=v(E^\times)$ is isotropic. By Zorn's lemma, $\Lambda_0$ lies in a maximal isotropic subgroup $\Lambda$. Then $M=E_\Lambda$ is a maximal subfield by Proposition~\ref{prop:cent}. Since $\Lambda_0+\Gamma_J\subseteq v(E(X_J)^\times)$, it follows from \eqref{eq:index} that
$$
 [\Lambda+\Gamma_J:\Lambda]\le [\Lambda_0+\Gamma_J:\Lambda_0]\le [E(X_J):E]_\nu<\infty
 \qquad\text{for }\nu=\ell,r.
$$
Now apply \eqref{eq:monodim}. Every monomial in $E$ has exponent in $\Lambda_0$, proving the last assertion.
\end{proof}

\begin{proof}[Proof of Theorem~\ref{thm:criterion}]
Clearly (i) implies (iv). In view of \eqref{eq:orders}, (iv) implies (ii) with $N_i=n_i$, even if the side of dependence varies with $i$.

Assume (ii). Then $\Lambda=\bigoplus_i N_i\mathbb{Z}\varepsilon_i$ satisfies $\rho(\Lambda,\Lambda)=1$. By \eqref{eq:monodim},
$$
\textstyle [E_\Lambda(D_J):E_\Lambda]_\ell=[E_\Lambda(D_J):E_\Lambda]_r
=\prod_{j\in J}N_j
\qquad\text{for every finite }J.
$$
This proves (i) by Lemma~\ref{lem:D}. Also $U=v^{-1}(\Lambda)\cap H=\langle k^\times,x_i^{N_i}\mid i\in I\rangle$ is abelian and normal in $H$, with $H/U\simeq\Gamma/\Lambda\simeq\bigoplus_i\mathbb Z/N_i\mathbb Z$ locally finite. Conversely, in (iii) take $N_i=\operatorname{ord}(x_iU)$. Since $x_i^{N_i}$ and $x_j^{N_j}$ commute, (ii) follows from \eqref{eq:rho}.

By Proposition~\ref{prop:replacement} and Lemma~\ref{lem:D}, (i) implies (v). The converse is clear.

In $\Gamma/R$ put $M_i=\ord(\varepsilon_i+R)=\mathop{\rm lcm}_{j\in I}\ord(q_{ij})$, possibly $\infty$. By \eqref{eq:index}, $M_i\le [F(x_i):F]$, with equality for $M_i<\infty$ by \eqref{eq:monodim}. If all $M_i$ are finite, then
$$
 \textstyle [F(D_J):F]=[\Gamma_J+R:R]\le\prod_{j\in J} M_j
 \qquad\text{for every finite }J .
$$
Thus $D\in\mathcal L$ if and only if every $M_i$ is finite.

Assume (ii) and set
$$
 I_n=\{i\in I\mid N_i\text{ divides }n!\}
 \qquad\text{and}\qquad \Delta_n=k(x_i\mid i\in I_n).
$$
For $i,j\in I_n$ we have $q_{ij}^{(n!)^2}=1$. Thus $\Delta_n\in\mathcal L$ by the criterion just proved, and $D_q=\bigcup_{n\ge1}\Delta_n$. This proves (vi), hence (vii).

Finally assume (vii). For each $i$ choose a member $B_i$ of the chain containing $x_i$. Since $B_i$ is locally finite, $h_i=\Irr_{Z_i}(x_i)$ exists for $Z_i=Z(B_i)$. Put $N_i=\deg h_i$. If $B_j\subseteq B_i$, then $q=q_{ij}=x_j^{-1}x_ix_jx_i^{-1}\in k\cap B_i\subseteq Z_i$. Thus
$$
 h_i(qx_i)=x_j^{-1}h_i(x_i)x_j=0\qquad\text{and hence}\qquad
 h_i(qT)=q^{N_i}h_i(T).
$$
As $h_i(0)\ne0$, $q_{ij}^{N_i}=1$. Interchanging $i,j$ if necessary, we obtain (ii).
\end{proof}

\begin{remark}\label{rem:countable-I}
For countable $I=\{i_1,i_2,\ldots\}$, put $N_{i_n}=\operatorname{lcm}_{m\le n}\operatorname{ord}(q_{i_ni_m})$. Then $q_{i_ni_m}^{N_{i_n}}=1$ for $m\le n$, so (ii) holds even if the first row has no common exponent.
\end{remark}

\section{The least number of generators}\label{sec:example}

Fix a prime $r\ne\operatorname{char}k$ and primitive $r^n$th roots of unity $\eta_n\in k$ for all $n\ge1$. We may take $k=\mathbb{Q}(\eta_n\mid n\ge1)$ in characteristic zero and $k=\overline{\mathbb{F}}_p$ in characteristic $p>0$.

\step{Two countable examples}
First take generators $u_i,v_i$ with $u_iv_i=\eta_1 v_iu_i$ for $i\ge1$, distinct pairs commuting elementwise. Then $D_q\in\mathcal L$ by Theorem~\ref{thm:criterion}. Since $R=r\Gamma$, it follows from \eqref{eq:monodim} and \eqref{eq:torcenter} that $[F(u_i,v_i\mid i\le s):F]=r^{2s}$, where $F=Z(D_q)$. Hence $[D_q:F]=\infty$. In the related construction of Shirvani and Wehrfritz \cite[3.2.8(b)]{SW}, the roots of unity have unbounded order.

Next take a generator $x$ and pairwise commuting generators $y_n$ with $xy_n=\eta_n y_nx$ for $n\ge1$. Set $N_x=1$ and $N_{y_n}=r^n$. By Theorem~\ref{thm:criterion}, $D_q$ is locally finite-dimensional over $k(x,y_n^{r^n}\mid n\ge1)$. No single $M_x>0$ is divisible by every $r^n$, so $D_q\notin\mathcal{L}$. In fact, the conjugates $y_n^{-1}xy_n=\eta_n x$ are distinct and lie in the commutative field $Z(D_q)(x)$. Thus $x$ is transcendental over $Z(D_q)$.

In this example we can compute the dimensions over a maximal subfield explicitly. Write $\varepsilon$ for the exponent of $x$ and $\varepsilon_n$ for that of $y_n$. On $\Gamma'=\bigoplus_{n\ge1}\mathbb Z\varepsilon_n$ let $\chi(\varepsilon_n)=\eta_n$ define a character. Then
$$
 R=\ker\chi\qquad\text{and}\qquad
 \Lambda=\mathbb Z\varepsilon+R=\Lambda^\perp.
$$
Indeed, an element $a\varepsilon+\beta$ with $\beta\in\Gamma'$ is orthogonal to $\Gamma'$ if and only if $r^n\mid a$ for all $n$, and to $\varepsilon$ if and only if $\chi(\beta)=1$. Thus $M=Z(D_q)(x)=E_\Lambda$ is maximal. Since $\langle\eta_1,\ldots,\eta_s\rangle=\langle\eta_s\rangle$, \eqref{eq:monodim} yields
$$
 [M(y_1,\ldots,y_s):M]_\ell=[M(y_1,\ldots,y_s):M]_r=r^s.
$$

\step{Two uncountable families}
For $s<t$ put $q_{st}=\eta_{m(s,t)}$, $q_{ts}=q_{st}^{-1}$ and $q_{ss}=1$. Consider the following choices.
\begin{enumerate}[leftmargin=*,nosep]
\item Take $I=\omega_1$. For each $t$ fix an injection $\iota_t\colon t\to\{1,2,\ldots\}$ and set $m(s,t)=\iota_t(s)$.
\item Take $I\subseteq\{0,1\}^{\mathbb N}$ of cardinality $\aleph_1$ containing all eventually zero sequences, ordered lexicographically. Let $m(s,t)$ be the first position where $s,t$ differ.
\end{enumerate}

\begin{prop}\label{prop:binary}
In both cases $D_q\in\mathcal W\setminus\mathcal S$. For each subfield $E$ of $D_q$ the powers of $x_s$ are linearly independent over $E$ on both sides for all but countably many $s$. In case \textup{(b)}, $Z(D_q)=k$.
\end{prop}

\begin{proof}
Set $J_d=\{s\mid n_s\le d\}$ with $n_s$ as in \eqref{eq:orders} for $E$. For $s<t$ in $J_d$,
$$
r^{m(s,t)}\mid n_sn_t\qquad\text{and hence}\qquad m(s,t)\le h=\lfloor\log_r(d^2)\rfloor.
$$
In (a), $|J_d\cap t|\le h$ for $t\in J_d$ by injectivity of $\iota_t$, so $|J_d|\le h+1$. In (b), $s\mapsto(s_1,\ldots,s_h)$ embeds $J_d$ in $\{0,1\}^h$. Thus $\{s\mid n_s<\infty\}=\bigcup_{d\ge1}J_d$ is countable. The assertion on powers follows from Lemma~\ref{lem:valuation}, whence $D_q\notin\mathcal S$. By Lemma~\ref{lem:D}, $D_q\in\mathcal W$.

In (b) take $0\ne\gamma=\sum_{u\in S}a_u\varepsilon_u$ with support $S$. Fix $s\in S$ and put $t_j=(s_1,\ldots,s_{j-1},1-s_j,0,\ldots)\in I$. For large $j$, $q_{ut_j}=q_{us}$ for $u\in S\setminus\{s\}$, so
$$
 \rho(\gamma,\varepsilon_{t_j})=\rho(\gamma,\varepsilon_s)q_{st_j}^{a_s}
 \qquad\text{with}\qquad \operatorname{ord}(q_{st_j}^{a_s})=r^j/\gcd(r^j,a_s).
$$
As these orders are unbounded, $\gamma\notin R$. Hence $Z(D_q)=k$ by \eqref{eq:torcenter}.
\end{proof}

\begin{proof}[Proof of Theorem~\ref{thm:intro-example}]
Take $k$ countable. By Proposition~\ref{prop:binary}, $D_q\in\mathcal W\setminus\mathcal S$. Now $|D_q|=|A|=|I|=\aleph_1$ and $D_q=Z(D_q)(x_s\mid s\in I)$. No countable set suffices by Corollary~\ref{thm:intro-countable}.
\end{proof}

Thus in every characteristic we have
$$
\mathcal C\subsetneq\mathcal{L}
      \subsetneq\mathcal{S}\subsetneq\mathcal{W}.
$$
By \eqref{classes}, each $D\in\mathcal W\setminus\mathcal L$ contains an element transcendental over its center. By Theorem~\ref{thm:criterion}(vii), neither ring in Proposition~\ref{prop:binary} is a union of a chain of locally finite division rings, although each is the directed union of its centrally finite $D_J$.

\paperpart{Algebraic division rings}

\section{Prescribing minimal polynomials}\label{sec:induction}

We now prove Theorem~\ref{thD}, which includes Theorem~\ref{thm:openai} when $p=0$. Throughout this part $\ell$ denotes a prime. As in \cite[\S\S2--3]{OpenAI}, we impose one polynomial relation at a time in central division algebras of increasing degrees. The induction in \cite[Theorem~2.1]{OpenAI} uses formal series in two noncommuting variables. In Proposition~\ref{ind} we vary $v$ in $y=vxv^{-1}$ to prescribe the minimal polynomial of $f(x,y)$ while preserving the form of the tangent cones at repeated points.

For the role of direct sums and of first and second variations in the earlier construction, see \cite[\S\S4--9]{OpenAI}. We work in the central division algebra at a generic point $P$ with function field $K$. In \S\ref{sec:root} we write $f(x,PxP^{-1})=\eta^Q$, with $\dd\eta\ne0$ in the nonconstant case. In \S\ref{sec:forms} we choose $g\in K(\eta)$ and use the reduced trace on its centralizer to estimate the ranks of the new quadratic forms. In \S\S\ref{sec:vary}--\ref{sec:fixed} we first vary, then fix, the coefficients of a monic annihilator of $g$. A dimension estimate in \S\ref{sec:construction} ensures generation by $x,y$.

\step{The induction}
Fix $d,\ell,p$ as in Theorem~\ref{thD} and a power $L\ge4$ of $\ell$. The multipliers $m,q,\ldots$ range over the \emph{admissible} values $1,L,L^2,\ldots$.

Let $k$ be a countable perfect field of characteristic $p$ containing all roots of unity, $A$ a central division $k$-algebra of degree $n=d\ell^a$, and $x\in A$ with $\operatorname{Irr}_k(x)=T^d-\alpha$. At each step we identify $x$ with $x\otimes1$. Put
$$
 U_m=(A\otimes_k\M_m(k))^\times,\qquad x_m=x\otimes I_m\quad\text{and}\quad
 y_m(g)=gx_mg^{-1}\quad\text{for }g\in U_m.
$$
We write $Z^{(b)}=Z\otimes I_b$ for repetition and $[a,b]=ab-ba$. In $\M_m$ put $\slm_m=\ker\Tr$ and $\pi_m(C)=C-m^{-1}\Tr(C)I_m$. We compute dimensions, ranks and local equations over an algebraically closed splitting field $\kk$. Assertions about division refer to the algebras before splitting.

\begin{definition}\label{data}
Fix $P\in A^\times$. For each $m$ let $X_m\subseteq U_m$ be a geometrically integral closed $k$-subvariety containing $P^{(m)}$ and stable under conjugation by $1\otimes\GL_m$. We require
$$
 g_1\oplus\cdots\oplus g_b\in X_{qb}
 \qquad\text{whenever }q,b\text{ are admissible and }g_1,\ldots,g_b\in X_q.
$$
By irreducibility it suffices to check the sum condition on germs at the repeated points. All previous equations must hold identically at $(x_m,y_m(g))$ on $X_m$.

Also, $X_1$ is smooth at $P$, and there is a subspace $V$ of $A$ with $V_0=T_PX_1\subseteq V$ such that
$$
 T_{P^{(m)}}X_m=V_0\otimes I_m\oplus V\otimes\slm_m\qquad\text{for all }m .                     \eqn{tangent}
$$
In this space the ideal of the tangent cone is generated by the entries of
$$
 \textstyle \pi_m(\sum_{i,j}\beta_a(H_i,H_j)C_iC_j)=0
 \quad\text{for }1\le a\le r,\qquad\text{where }\sum_i H_i\otimes C_i\in V\otimes\slm_m . \eqn{moments}
$$
The bilinear forms $\beta_a$ on $V$ are independent of $m$. With $\beta_\lambda=\sum_a\lambda_a\beta_a$, we require, even after scalar extension,
$$
 \beta_a(v,H)=-\beta_a(H,v)\quad\text{for }v\in V_0,\ H\in V
 \quad\text{and}\quad \rk(\beta_\lambda|_{V_0})\ge R\ge4r^2+2r\quad\text{when }\lambda\ne0.
$$
Take $R=\infty$ if $r=0$.
\end{definition}

Write $\nu_0=\dim V_0$, $\nu_1=\dim V$ and set
$$
 c=\nu_1-r,\qquad u=\nu_0-c\qquad\text{and}\qquad\gamma=c/n^2 .
$$
We shall see that $\dim X_m=cm^2+u$. In \S\ref{sec:construction} we start with $(u,\gamma)=(0,1)$ and use the following proposition to keep $\gamma$ sufficiently large for $x$ and its conjugate to generate the algebra.

\begin{prop}\label{ind}
Let $k,A,x,P,(X_m)$ be as in Definition~\ref{data}, with $u\ge0$. Given $f\in k\langle X,Y\rangle$ and $N_0\in\mathbb Z_{>0}$, there is a central division algebra $A_+$ over a countable perfect extension $k_+/k$ with a $k_+$-algebra embedding
$$
 A\otimes_k k_+\hookrightarrow A_+,\quad x\otimes1\longmapsto x_+,
 \qquad\text{where}\quad n_+=\deg A_+=nL^j\quad\text{for some }j\ge1.
$$
Thus $A\otimes_k k_+$ is division and $\operatorname{Irr}_{k_+}(x_+)=T^d-\alpha$. One can choose $P_+\in A_+^\times$ and $(X_m^+)$ satisfying Definition~\ref{data} over $k_+$ for $A_+,x_+$. On each $X_m^+$ the old equations hold, together with
$$
 h_+(f)=0,\qquad\text{where}\quad h_+=\operatorname{Irr}_{k_+}(f(x_+,P_+x_+P_+^{-1})).
$$
For some $N=nL^i\ge N_0$ with $0\le i\le j$, we have $u_+\ge u$ and $\gamma_+\ge\gamma-1/N$.
\end{prop}

We prove Proposition~\ref{ind} in \S\S\ref{sec:equations}--\ref{sec:fixed}. In characteristic zero, $Q=1$ and $G=F$ in \S\ref{sec:root}. In this case the reader may pass from \eqref{mixedrow} to \S\ref{sec:forms}.

\section{Equations at repeated points}\label{sec:equations}

For $(Y_m)$ in \S\ref{sec:vary} retain \eqref{tangent} and \eqref{moments}, replacing direct sums by repetition $Y_q\to Y_{qb}$, $Z\mapsto Z^{(b)}$. We allow $V_0\not\subseteq V$ and impose the skew symmetry and rank conditions with a subspace $B\subseteq V_0\cap V$ in place of $V_0$. For $(X_m)$ take $B=V_0$.

Let $M(y)x=b(y)$ be a system of $t$ equations over a polynomial ring or a regular local ring in $y$. The quotient is a normal complete intersection domain if
$$
 \operatorname{codim}\{y\mid\rk M(y)=t-d\}\ge d+2\qquad\text{for every }d>0.
$$
Indeed, if $\rk M=t-d<t$ at a prime $\mathfrak p$ containing the equations, elimination of $t-d$ variables yields $\operatorname{ht}\mathfrak p\ge(d+2)+(t-d)=t+2$. By the height theorem every component meets the locus $\rk M=t$, where inverting a full minor leaves a polynomial ring in the free variables. Thus there is one component of codimension $t$, generically reduced. The complete intersection has no embedded primes and is regular in codimension one. Serre's criterion now implies normality (see \cite[Tags 0BBZ and 031S]{Stacks}).

\begin{lemma}\label{cone}
The cone in $V\otimes\slm_m$ defined by \eqref{moments} is a geometrically integral normal complete intersection of codimension $r(m^2-1)$.
\end{lemma}
\begin{proof}
We may assume $r>0$ and $m>1$. For the choice of vectors below we may work over any infinite perfect field of definition, denoted here by $k$. Put $a=2r+1$ and $f_i(x)=\beta_i(x,-)|_B$. We first choose $e_1,\ldots,e_a\in B$ so that $\beta_i(e_h,e_j)=0$ for all $i,h,j$ and the $ar$ forms $f_i(e_j)$ are independent.

Suppose $e_1,\ldots,e_j$ have been chosen, $j<a$. Put
$$
 W=\langle f_i(e_h)\mid 1\le i\le r,\ 1\le h\le j\rangle
 \quad\text{and}\quad B'=\{x\in W^\perp\mid\beta_i(x,x)=0\ \text{for all }i\}.
$$
By skew symmetry $\beta_i(x,x)$ vanishes unless $p=2$, when it is the square of a linear form over the perfect field $k$. Thus $\operatorname{codim}_B B'\le(j+1)r$. For $x\in B'$ let $T_x:k^r\to B^*/W$ take $\lambda$ to $\sum_i\lambda_i f_i(x)+W$. Choose $e=e_{j+1}\in B'$ with $s=\rk T_e$ maximal. Since $k$ is infinite, all $(s+1)$-minors of $T_e+tT_x$ vanish identically. With $T_e$ in rank normal form, comparison of coefficients of $t$ shows that $T_x(\ker T_e)\subseteq\im T_e$. Thus $0\ne\lambda\in\ker T_e$ would imply
$$
 s\ge\dim\{T_x\lambda\mid x\in B'\}\ge R-\dim W-\operatorname{codim}_B B'
 \ge R-(2j+1)r\ge r,
$$
a contradiction.

Extend the $e_j$ to a basis of $V$. Writing the variable as $\sum_j e_j\otimes X_j+Y$, with $Y$ in the remaining coordinates, we obtain from \eqref{moments}
$$
 \textstyle L_Y(X)=(\sum_j[X_j,C_{ij}])_i=b(Y),\qquad
 \text{where}\quad C_{ij}=(\beta_i(e_j,-)\otimes\id)Y .
$$
The $C_{ij}$ are independent $\slm_m$ coordinates of $Y$. Over an algebraic closure let $Y$ be generic on any component of $\{Y\mid\dim\operatorname{coker}L_Y=d\}$ with $d>0$. For $Z$ generic in $\ker L_Y^*$ over the field of $Y$ we have by trace duality
$$
 \textstyle Z=(Z_i)\in\slm_m^r\quad\text{and}\quad\sum_i[C_{ij},Z_i]=0\quad\text{for }1\le j\le a.
$$

Put $M=\M_m$ and $z=\dim\sum_i[M,Z_i]$. Since $Z\ne0$ and $m$ is invertible, some $Z_i$ is nonscalar. Choose $v$ with $v,Z_iv$ independent. Then $[T,Z_i]v=T(Z_iv)$ runs through the column space as $T$ varies with $Tv=0$. Hence $z\ge m$.

For each $i$ write $Z_i=P_0J_iP_0^{-1}$ with $J_i$ in Jordan form. The solution space of $Z_iP=PJ_i$ is $C_M(Z_i)P_0$, of codimension $\dim[M,Z_i]\le z$. Since $\det P$ is a nonzero polynomial in the free entries of $P$, we may take these in the field of constants with $\det P\ne0$. Thus $\td(Z_i)\le\td(P,J_i)\le z+m\le2z$.

For fixed $Z$ the $a$ equations on $Y$ involve disjoint sets of coordinates and each has rank $z$, since $[\slm_m,Z_i]=[M,Z_i]$. If $Y$ has $N$ scalar coordinates, then
$$
 \td(Y)+d=\td(Y,Z)\le2rz+N-az=N-z\le N-2.
$$
Thus the codimension is at least $d+2$, as required.
\end{proof}

If the initial forms $f_1^*,\ldots,f_t^*$ of elements of a local ring $S$ form a regular sequence, then
$$
 \gr(S/(f_1,\ldots,f_t))=(\gr S)/(f_1^*,\ldots,f_t^*).
$$
Indeed, $\operatorname{ord}(fg)=\operatorname{ord}f+\operatorname{ord}g$ if $f^*$ is regular, so we may factor out one $f_i$ at a time. After linear elimination, lifts of \eqref{moments} generate the completed ideal if these quadrics generate its initial ideal. By Lemma~\ref{cone} the completed local ring is a complete intersection domain of dimension $\nu_0+(\nu_1-r)(m^2-1)=cm^2+u$.

Each nonzero maximal Jacobian minor of the quadrics is the initial form of the corresponding minor for the lifts. Thus the singular locus has codimension at least two, as on the cone. Normality follows by Serre's criterion, and these properties descend from the completion.

\begin{lemma}\label{weights}
Let $S=\operatorname{diag}(S_1,\ldots,S_m)\in \mathcal V$ be near $P^{(m)}$, where $\mathcal V=X_m$ or $Y_m$. In the ambient local ring at $S$ let $I=I(\mathcal V)$ and $\m=\m_S$. Under diagonal conjugation the only possible nonzero weights of $I/\m I$ are
$$
 (i,j):t\longmapsto t_i/t_j\quad\text{with }i\ne j,\qquad\text{each of multiplicity }\mu=\dim A-\nu_1+r .
$$
If $v\in T_S\mathcal V$ and $\operatorname{supp}v\subseteq I_0\times I_0^c$ for some $I_0\subseteq\{1,\ldots,m\}$, then $S+\kk v\subseteq \mathcal V$.
\end{lemma}
\begin{proof}
At $S=P^{(m)}$, \eqref{tangent} and \eqref{moments} yield the torus decomposition
$$
 I/\m I\simeq\mathbf1^{\,\dim A-\nu_0}\oplus
 \slm_m^{\,\dim A-\nu_1}\oplus\slm_m^r ,
$$
where $\mathbf1$ is trivial and the last summand comes from the quadrics. Choose polynomial weight vectors lifting a basis. By Nakayama's lemma \cite[Tag 00DV]{Stacks}, they generate $I$ locally, and the set is minimal since its size is $\operatorname{codim} \mathcal V$.

For $v\ne0$ put $J=\{f(S+sv)\mid f\in I\}\subseteq\mathcal O_{\mathbb A^1,0}$. If $J\ne0$, tangency implies $J=(s^h)$ with $h\ge2$. For $t_i=t$ on $I_0$ and $t_i=1$ elsewhere, $s\mapsto ts$. The equivariant surjection
$$
 I/\m I\twoheadrightarrow J/sJ=(s^h)/(s^{h+1})
$$
would force $t^h\in\{1,t,t^{-1}\}$. Thus $J=0$. Since $(S^{-1}v)^2=0$, the line consists of units, hence lies in $\mathcal V$ by closedness.
\end{proof}

At a repeated point, taking quadratic parts on the tangent space identifies $\ker(I/\m I\to\m/\m^2)$ with the span of the entries in \eqref{moments}. Indeed, $\m I$ contributes nothing there, and after linear elimination the independent quadrics lift to minimal generators. Under $Z\mapsto Z^{(m)}$ the linear parts at size $qm$ restrict onto those at size $q$ by \eqref{tangent}. So do the quadrics, since $\pi_{qm}(C\otimes I_m)=\pi_q(C)\otimes I_m$. Hence the restricted ideal is the full ideal near $P^{(q)}$ by Nakayama's lemma.

For $X$ we may vary a group of $q>1$ blocks, keeping the other blocks fixed. At weight $(i,j)$ within this group the linear parts restrict onto those of the smaller ideal. Since $q\ge L\ge4$, choose $h\ne i,j$ in the group. Then the coefficient of $H\otimes E_{ih},J\otimes E_{hj}$ in entry $(i,j)$ of \eqref{moments} is $\beta_a(H,J)$. Thus restriction on minimal equations of weight $(i,j)$ is onto. Since both spaces have dimension $\mu$, it is an isomorphism near the repeated point.

For unequal admissible block sizes with admissible sum $N$, the number of smallest blocks is divisible by $L$. Grouping them $L$ at a time shows inductively that the sum belongs to $X_N$.

Suppose two such sums have blocks $A_1,A_2$ of sizes $u_1,u_2$ in common. Form a larger sum using these two blocks once, both lists of remaining blocks and enough copies of $P$ to reach an admissible size. Let a torus act by scalars $t_1,t_2$ on $A_1,A_2$ and trivially elsewhere. At the repeated point, restriction to either sum on the conormal space of weight $t_1/t_2$ is a direct sum of $u_1u_2$ isomorphisms as above. It remains an isomorphism nearby since the conormal module and its weight summands are locally free. Thus the mixed differentials on the $(1,2)$ block have the same span for both sums.

Conversely, let $m>1$, so $m\ge L\ge4$, and consider a $\GL_m$-stable space of quadrics on $V\otimes\slm_m$ with only the weights of Lemma~\ref{weights}. Write the variable as $\sum_i e_i\otimes C_i=(X_{uv})$ in a basis $(e_i)$ of $V$. A quadric of weight $(1,2)$ involves only the pairs $X_{1j},X_{j2}$ for $j\ne1,2$ and $X_{12},X_{jj}$ for arbitrary $j$. Transvections outside $1,2$ fix it, since all other terms would have forbidden weights. So do signed interchanges of the outside indices. Hence for $j\ne1,2$ the coefficients of $X_{1j},X_{j2}$ have a common matrix $(b_{ih})$, and the coefficients of $X_{12},X_{jj}$ are likewise independent of $j$.

Subtracting entry $(1,2)$ of $\sum b_{ih}C_iC_h$ and using $\sum_jX_{jj}=0$ leaves $T(X_{12},X_{11})+U(X_{12},X_{22})$ with $T,U$ bilinear. Its translates still have only the allowed weights. For $j\ne1,2$ the coefficients of $t^2$ under conjugation by $I+tE_{1j}$ and $I+tE_{j2}$ are $T(X_{j2},X_{j1})$ and $U(X_{1j},X_{2j})$, respectively. Both weights are forbidden, so $T=U=0$. Thus the coefficient on $(1,3),(3,2)$ determines the quadric even in characteristic two.

More generally, for distinct $\alpha,\tau,\beta$ the \emph{ordered coefficient} of an equation $f$ at $S$ on $(\alpha,\tau),(\tau,\beta)$ is the bilinear form
$$
 (H,J)\longmapsto [uv]\, f(S+uH\otimes E_{\alpha\tau}+vJ\otimes E_{\tau\beta}),
$$
where $[uv]$ denotes the coefficient of $uv$. This assignment is linear in $f$.

\section{Changing the base point}\label{sec:basepoint}

Here and in \S\ref{sec:forms} we estimate ranks by specializing the Jacobian.

\begin{lemma}\label{ranktest}
Let $\mathcal J,M_b$ be matrices regular near $P$ on an integral variety over an algebraically closed field. Suppose $M_b$ represents a bilinear form in the column variables of $\mathcal J$ and depends linearly on the row coefficients $b$. Put $\mathcal J_0=\mathcal J(P)$, $U=\ker\mathcal J_0$ and $h_P=\dim\ker\mathcal J_0^t$. For $v$ on the tangent cone at $P$ set
$$
 L_v=\{b\in\ker \mathcal J_0^t\mid b^t(\dd \mathcal J)_P(v)U=0\}.
$$
For $\sigma\in\mathbb Z_{\ge0}$ suppose $\rk(M_b(P)|_U)\ge\sigma$ for all $0\ne b\in L_v$. Then at a geometric generic point
$$
 h=\dim\ker \mathcal J^t\le\dim L_v\quad\text{and}\quad
 \rk(M_b|_{\ker \mathcal J})\ge\sigma-2(h_P-h)\quad\text{for }0\ne b\in\ker \mathcal J^t. \eqn{test}
$$
\end{lemma}

\Needspace{6\baselineskip}
\begin{proof}
By row and column operations invertible at $P$ we may write
$$
 S\mathcal J T=\bigl(\begin{smallmatrix}I&0\\0&A\end{smallmatrix}\bigr),
 \qquad\text{where}\quad A(P)=0\quad\text{and}\quad\rk A=h_P-h\ \text{generically}.
$$
Replace $M_b$ by $T^tM_{S^tb}T$ and restrict to the remaining row coefficients and free column variables. The derivatives of $S,T$ contribute nothing between the two kernels of $\mathcal J_0$, so $L_v$ is the left kernel of $A_1=(\dd A)_P(v)$. A nonzero minor of $A_1$ is the value at $v$ of the initial form of the corresponding minor of $A$. Thus $\rk A\ge\rk A_1$, proving the first inequality.

The entries of $b^tA_1$ and the $\sigma$-minors of $M_b(P)$ have no common nonzero root. It follows from the homogeneous Nullstellensatz (cf.~\cite[Tag 00FV]{Stacks}) that their monomial multiples span all forms in $b$ of some degree. Choose a basis among these multiples and replace $A_1,M_b(P)$ by $A,M_b$. If $j$ basis elements involve $b^tA_1$, the new coefficient determinant $\Delta$ lies in $\m^j$. Its class in $\m^j/\m^{j+1}$ evaluates at $v$ to the original determinant, so $\Delta\ne0$. Thus the multiples still span generically, whence $\rk M_b\ge\sigma$ for $0\ne b\in\ker A^t$. Restricting both arguments to $\ker A$ lowers the rank by at most $2\rk A=2(h_P-h)$, proving \eqref{test}.
\end{proof}

\begin{lemma}\label{move}
Let $P'$ be a geometric generic point of $\mathcal V_q$, where $\mathcal V=X$ or $Y$ and $q>1$. At each $(P')^{(m)}$, \eqref{tangent} holds with $V'_0=T_{P'}\mathcal V_q$ and a fixed $V'\subseteq A\otimes\M_q$. After linear elimination the $r'(m^2-1)$ remaining equations have quadratic parts as in \eqref{moments} for fixed bilinear forms $\beta'_1,\ldots,\beta'_{r'}$ on $V'$, where
$$
 r'\le r,\qquad \dim V'=cq^2+r'\quad\text{and}\quad
 \rk\beta'_\lambda\ge q^2R-2(rq^2-r')\quad\text{when }\lambda\ne0. \eqn{growth}
$$
For $\mathcal V=X$ and $q$ sufficiently large, the geometric conditions of Definition~\ref{data} hold at $P'$ with $(\gamma',u')=(\gamma,u)$.
\end{lemma}
\begin{proof}
For $m>1$ put $T=T_{(P')^{(m)}}\mathcal V_{qm}$ and $V'_m=\{H\mid H\otimes E_{12}\in T\}$. Since the conjugates of $E_{12}$ span $\slm_m$, we have $V'_m\otimes\slm_m\subseteq T$. Modulo $V'_m$ every $H\in T$ is diagonal by weights and permutations. Conjugating $\diag(H_1,\ldots,H_m)$ by $I_m+E_{ij}$ shows that $H_j-H_i\in V'_m$. Thus $(1\otimes\pi_m)T=V'_m\otimes\slm_m$. By \S\ref{sec:equations} the scalar part of $T$ is $V'_0\otimes I_m$, and testing $H\otimes E_{12}\otimes I_b$ one weight at a time shows $V'_m=V'_{mb}$. Write $V'$ for this common space.

Group the $qm$ copies of $P$ into $m$ blocks of $q$. By an \emph{outer weight} we mean a weight for the torus acting by a scalar on each of these $m$ blocks. By the proof of Lemma~\ref{weights} the $\mu q^2$ equations of outer weight $(1,2)$ remain minimal nearby. For $Z\in\mathcal V_q$ let $\mathcal J(Z)$ be their Jacobian in block $(1,2)$ at $Z^{(m)}$. Since $\ker \mathcal J(P')=V'$,
$$
 r'=\dim\ker \mathcal J(P')^t=\mu q^2-q^2\dim A+\dim V'=\dim V'-cq^2 .
$$
As $\dim V'_0=cq^2+u$, elimination in this complete intersection leaves $\dim T-\dim \mathcal V_{qm}=r'(m^2-1)$ equations. Let $I$ be the ideal of the smooth repeated locus in the smooth ambient space after elimination. Along this locus the Jacobian has constant rank near $(P')^{(m)}$. Each remaining equation $f$ satisfies $f\in I$ and $\dd f\equiv0\bmod I$, whence $f\in I^2$. Its quadratic part therefore involves only the traceless variables.

Put $S=P^{(q)}$ and $\mathcal J_0=\mathcal J(S)$. By \eqref{tangent} and \eqref{moments}, $\ker \mathcal J_0=V\otimes\M_q$ and $\operatorname{coker}\mathcal J_0\simeq\M_q^r$. By Lemma~\ref{cone} with $V$ replaced by $B$, the cone in $B\otimes\slm_q$ is integral. Over the algebraically closed field $\kk$ we may therefore choose a smooth point $v=\sum_j v_j\otimes U_j$ on it. Since $\beta_a(H,v_j)=-\beta_a(v_j,H)$, the map induced by $(\dd \mathcal J)_S(v)$ is
$$
 \textstyle A_1(H\otimes C)=(\sum_j\beta_a(v_j,H)[U_j,C])_{a=1}^r .
$$
On $B\otimes\slm_q$ this is just the differential of \eqref{moments} at $v$. Since the cone has codimension $r(q^2-1)$, we have $\im A_1=\slm_q^r$ and $L_v=\{\lambda\otimes\Tr_q\mid\lambda\in\kk^r\}$.

Let $M_b(Z)$ be the ordered coefficient on $(1,3),(3,2)$ in the quadratic part of the row combination $b$ at $Z^{(m)}$. For $b=\lambda\otimes\Tr_q$ it follows from \eqref{moments} that
$$
 M_b(S)(H\otimes C,J\otimes C')=\beta_\lambda(H,J)\Tr(CC').
$$
By trace duality the rank is $q^2\rk\beta_\lambda\ge q^2R$ for $\lambda\ne0$. For a basis $b_1,\ldots,b_{r'}$ of $\ker \mathcal J(P')^t$ put $\beta'_a=M_{b_a}(P')|_{V'}$. Now Lemma~\ref{ranktest} at $S$ with $h_S=rq^2$ and $h=r'$ proves \eqref{growth}.

In particular the $\beta'_a$ are independent. By \S\ref{sec:equations} the quadrics of weight $(1,2)$ are the corresponding entries of the matrices $Q_a$ in \eqref{moments}. As $Q_a(H\otimes E_{13}+J\otimes E_{32})=\beta'_a(H,J)E_{12}$, the joint values span $\slm_m^{r'}$ by conjugation. Thus the conjugates of these entries span all $r'(m^2-1)$ quadratic parts. Since $\pi_{mb}(C\otimes I_b)=\pi_m(C)\otimes I_b$, repetition embeds the space of forms at $mb$ in that at $m$. Both have dimension $r'$.

For $X$, varying one copy shows $V'_0\subseteq V'$. Take $m=L^2$ and vary two disjoint groups of $L$ copies in the directions $w\otimes E_{hh}$ and $H\otimes E_{ij}$, where $w\in V'_0$, $H\in V'$ and $h,i,j$ are distinct. By direct sums the mixed term vanishes. As $\pi_m(E_{hh})=E_{hh}-I_m/m$, this says $\beta'_a(w,H)+\beta'_a(H,w)=0$. Since $\dim V'-\dim V'_0=r'-u$, for $\lambda\ne0$ and $q$ sufficiently large,
$$
 \rk(\beta'_\lambda|_{V'_0})\ge q^2R-2(rq^2-r')-2(r'-u)=q^2(R-2r)+2u\ge4(r')^2+2r'.
$$
Lemma~\ref{cone} and the initial form argument of \S\ref{sec:equations} now apply. Since $c'=\dim V'-r'=cq^2$, we have $c'/(nq)^2=\gamma$ and $\dim V'_0-c'=u$.
\end{proof}

Write $k^{\rm perf}$ for the perfect closure of a field $k$. The algebra $\widetilde A$ below must remain division over the function field of the twist. For a related use of symbol algebras, see \cite[Lemma~4.3 and \S11.1]{OpenAI}.

\begin{lemma}\label{twist}
Let $\mathcal V=X$ or $Y$. For each $m$ there is a central simple algebra $C$ of degree $m$ over a countable perfect extension $k'/k$ such that $\widetilde A=A\otimes_k C$ remains division over $k'(Z)$, where $Z\subseteq\widetilde A^\times$ is the twist of $\mathcal V_m$ by $C$. For $H=k'(Z)^{\rm perf}$ and the generic point $g$ of $Z$,
$$
 g\in\widetilde A_H^\times,\qquad \operatorname{ind}\widetilde A_H=nm
 \quad\text{and}\quad\operatorname{ind}A_H=n .
$$
\end{lemma}
\begin{proof}
Choose $\omega\in k$ of order $m$. As in Lam \cite[(1.8)]{Lam}, consider the skew Laurent series division ring
$$
 \Delta=A((\xi))((\zeta;\sigma)),\qquad\text{where}\quad \sigma|_A=\id\quad\text{and}\quad\sigma(\xi)=\omega^{-1}\xi .
$$
Then $\xi\zeta=\omega\zeta\xi$, so $C_0=k_{\rm s}[\xi,\zeta]$ is the symbol algebra over $k_{\rm s}=k(\xi^m,\zeta^m)$. By simplicity, multiplication embeds $A\otimes_k C_0$ in $\Delta$, whence $A\otimes_k C_0$ is division. Put $k'=k_{\rm s}^{\rm perf}$ and $C=C_0\otimes_{k_{\rm s}} k'$. For $p>0$ each finite intermediate extension $L'/k_{\rm s}$ in $k'$ satisfies $\gcd([L':k_{\rm s}],nm)=1$. In view of \cite[\S9, Corollary~8]{Draxl}, $\widetilde A$ is a division algebra. The same argument applies to $H/k'(Z)$.

Any two splittings of $C$ over the same field differ by an inner automorphism. Since $(g\otimes I_b)\mathcal V_{mb}(g\otimes I_b)^{-1}=\mathcal V_{mb}$ for $g\in\GL_m$, the inverse image of $\mathcal V_{mb}$ in $(\widetilde A\otimes\M_b)^\times$ descends to $k'$, compatibly with repetition, conjugation on $\M_b$ and the prescribed sums. For $b=1$ we have $z=P\otimes1\in Z(k')$.

At size $L$ the ordered coefficients on $(1,3),(3,2)$ recover $\mathcal B=\langle\beta_1,\ldots,\beta_r\rangle$ over $k$ by \S\ref{sec:equations}. Take a $k$-basis of this space. Enlarging $B$ to the $k$-space $V_0\cap V\cap\bigcap_{\beta\in\mathcal B}\operatorname{rad}(\beta+\beta^t)$ cannot lower the ranks.

Let $w$ be the generic point of the tangent cone at $z$ and put $T=k'(w)$. For $r>0$ and $m>1$ choose the $e_j$ of Lemma~\ref{cone} over $k$. With $\ker\trd_C$ in place of $\slm_m$ the equations at $w$ read
$$
 L_Y(X)=b(Y),\qquad\text{where}\qquad \rk L_Y=r(m^2-1)
$$
as is seen after splitting $C$. Solving for the pivot coordinates of $X$ shows that $T/k'$ is purely transcendental. This is clear also if $r=0$ or $m=1$.

After linear elimination at $z$ lift these rows to equations $f_i$. In the system
$$
 t^{-2}f_i(tW)=0\quad\text{for all }i,\qquad\text{with}\quad W(0)=w ,
$$
the Jacobian in the pivot coordinates at $(0,w)$ is the invertible submatrix of $L_Y$ chosen above. Fix the free coordinates at their values at $w$ and solve successively for $W$ over $T[[t]]$, taking $W=w$ if there are no equations. For $0\ne g_0\in\widehat{\mathcal O}_{Z,z}$ of order $s$,
$$
 g_0(tW)\equiv t^s g_0^*(w)\pmod{t^{s+1}}\qquad\text{with}\qquad g_0^*(w)\ne0 .
$$
Thus $k'(Z)\hookrightarrow T((t))$ and $\widetilde A_{k'(Z)}\hookrightarrow\widetilde A_T((t))$. The latter ring is division, so $\widetilde A_{k'(Z)}$, $\widetilde A_H$ and $A_H$ are division as well.
\end{proof}

\section{Regularity of the Frobenius root}\label{sec:root}

Write $F_m(v)=f(x_m,y_m(v))$ and let $\chi_{F_m}$ be its reduced characteristic polynomial. We call the twist of $X_m$ in Lemma~\ref{twist} a \emph{division form}. For each preliminary change of degree we apply the lemma to the original $X$ with the total multiplier, using the same field $\kappa=k(t_1,t_2)^{\perf}$ for the independent symbol parameters $t_1,t_2$. We compare the forms over $\overline\kappa$ before adjoining the generic points. All differentials are taken over $\kappa$, before passage to perfect closures of function fields.

If $\chi_{F_m}$ is constant for every $m$, then $\chi_{F_m}=\chi_{F_1(P)}^m$ by repetition. Since the original algebra stays division, $\Irr_k(F_1(P))$ remains irreducible over the function field of each division form. Hence it is the generic minimal polynomial and annihilates $F_m$ on $X_m$. Lemmas~\ref{move} and~\ref{twist} now prove Proposition~\ref{ind} with $N=n_+\ge N_0$ and $(u_+,\gamma_+)=(u,\gamma)$.

\step{Choice of the base point}
Otherwise $\chi_{F_m}$ is nonconstant for all large $m$. At the generic point $P$ of a division form write $K=\kappa(P)$ and let $D$ be the resulting central division $K$-algebra of degree $n$, using $n$ henceforth for the current degree. Suppressing the multiplier, put
$$
 \psi=\Irr_K(F(P)),\qquad \chi_F=\psi^{b_F}\qquad\text{and}\qquad b_F=n/\deg\psi .
$$
Since $\deg\psi\mid n$ and $n$ is a unit in $K$, $\psi$ is separable and $b_F$ is a unit. Successive comparison in $\chi_F=\psi^{b_F}$ shows that the coefficients of $\psi$ are regular wherever $F$ is regular.

If $F(P)$ were algebraic over $\kappa$, its minimal polynomial over $\kappa$ would remain irreducible over $K$ by geometric integrality, contrary to the nonconstancy of $\chi_F$. Thus every root of $\psi$ is transcendental over $\kappa$. After extending the constants to a common splitting field, the polynomials $\psi_i$ of independent generic blocks $P_i$ are pairwise coprime. Indeed, a common root would be algebraic over both block fields, hence over the constants by additivity of transcendence degree.

Let $\psi',b'$ correspond to the degree $mn$. By regularity of the coefficients we may specialize at $S=\bigoplus_{i=1}^m P_i$, obtaining
$$
 \textstyle (\psi'|_S)^{b'}=\chi_{F_m}(S)=\prod_i\psi_i^{b_F}.
$$
As the $\psi_i$ are separable and pairwise coprime, $b'\mid b_F$. Starting at a degree for which $b_F$ is least, we have $b'=b_F$ and $\psi'|_S=\prod_i\psi_i$. Compare the argument on multiplicities in \cite[Lemmas~4.4 and~4.5]{OpenAI}.

In characteristic zero put $Q=1$ and $\phi=\psi$. For $p>0$ take the largest power $Q$ of $p$ for which
$$
 \textstyle \psi=\phi^{[Q]},\qquad\text{where}\quad
 \phi=\sum_i a_iT^i\in K[T]\quad\text{and}\quad \phi^{[Q]}=\sum_i a_i^QT^i .
$$
Indeed, extend a transcendental coefficient $v$ of $\psi$ to a transcendence basis $v,v_2,\ldots,v_e$ of $K/\kappa$. Then $Q\le[K:\kappa(v,v_2,\ldots,v_e)]$. For sufficiently large blocks Lemma~\ref{move} and \S\ref{sec:equations} ensure normality near $P^{(m)}$. There $\psi_m$ specializes to $\psi^m$ and the coefficient roots of $\psi_m$ are regular by integrality. If $Q_m$ is the enlarged power, successive comparison in $\psi^m$ puts every coefficient of $\psi$ in $K^{Q_m}$ since $m$ is a unit. Here the comparison descends since the extension of constants is separable. Thus $Q_m\le Q$.

Retain degrees from which $b_F,Q$ are constant. Fix the division form of the chosen block, leaving the further multiplier $m$ split. Denote this family again by $X_m$ and its maps by $F_m$. Over $K$ the ambient algebra is $\M_m(D)$. Over a common finite Galois extension of the constants the two splittings differ by conjugation, which preserves $\chi_{F_m}$. The monic $b_F$th root $\psi_m$ and its coefficient roots are unique, hence Galois invariant. Thus $\psi_m,\phi_m$ descend, and the identities
$$
 \chi_{F_m}=\psi_m^{b_F},\qquad \psi_m(F_m)=0\qquad\text{and}\qquad
 \psi_m=\phi_m^{[Q]}
$$
hold since they do so after splitting.

Denote the first multiplier $L>1$ by $a$ and put $\mu=n^2-\dim V+r=n^2-c$. We can and do assume
$$
 R>2(n+r),\qquad R-2\ge4r^2+2r\qquad\text{and}\qquad R-2r>r(a-1)+2 . \eqn{initialbounds}
$$
Indeed, a preliminary change by $q$ replaces $n$ by $nq$ and $r$ by $r'\le r$. By Lemma~\ref{move} the rank on $V'_0$ is at least $q^2(R-2r)+2u$. For $r>0$ we have $R-2r\ge4r^2>0$ by Definition~\ref{data}, so we may choose $q$ large enough for \eqref{initialbounds}. Thereafter $R-2r>2n$ and $R-2r\ge4r^2+2$, from which it follows that for every $q\ge a$,
$$
 q^2(R-2r)>\max\{2(nq+r),\,4r^2+2r+2,\,r(a+1)+2\}.
$$
Thus \eqref{initialbounds} persists under further changes. For $r=0$ the conditions are void.

\step{The centralizer}
Put $z=F(P)$ and $E_0=K(z)$. Since $\psi=\phi^{[Q]}$ is irreducible and separable, so is $\phi$. The class of $T$ modulo $\phi$ generates the same field as its $Q$th power, for both have degree $\deg\psi$. Thus
$$
 E_0=K(\eta),\qquad \eta^Q=z,\qquad \phi(\eta)=0
 \quad\text{and}\quad \dd\eta\ne0\ \text{in }\Omega^1_{E_0/\kappa}.
$$
Indeed, in characteristic zero $\eta$ is transcendental over $\kappa$. If $p>0$ and $\dd\eta=0$, it follows from \cite[Tag 031W]{Stacks} that $\eta\in E_0^p$, since $\kappa$ is perfect. The $p$th root would then generate $E_0$ over $K$, contrary to the choice of $Q$ on comparing minimal polynomials.

Write $G(P)=\eta$ and denote the corresponding rational map at multiplier $m$ by $G_m$. Wherever $\phi$ is separable, $1,T^Q,\ldots,T^{(\deg\phi-1)Q}$ form a basis modulo $\phi$, as one sees over each residue field. Expressing $T$ in this basis and substituting $F$ for $T^Q$ shows that $G$ is regular there, $G^Q=F$, and $G$ respects independent sums.

\begin{lemma}\label{centraldecomp}
Let $B=C_D(E_0)$ and $J=[z,D]$. Then $B$ is central division of degree $b_F$ over $E_0$ and
$$
 D=B\oplus J,\qquad J=[\eta,D]\qquad\text{and}\qquad
 D\otimes_K E_0\simeq\End_B(D_B),\quad d\otimes e:v\mapsto dve .
$$
Let $(O,\mathfrak n)$ be a complete local $K$-algebra. For $\xi=z$ or $\eta$ and $Z\in\M_m(D)\otimes_K O$ with $Z\equiv\xi I_m\bmod\mathfrak n$, there is a unique $S\in1+\M_m(J)\otimes_K\mathfrak n$ with $S^{-1}ZS\in\M_m(B)\otimes_K O$.
\end{lemma}
\begin{proof}
According to the centralizer theorem in \cite[Tag 074T]{Stacks}, $Z(B)=E_0$ and $\deg B=n/[E_0:K]=b_F$. The indicated map is an isomorphism by simplicity and dimension. On $D_B$, $\ad\xi=L_\xi-R_\xi$ is semisimple since $L_\xi$ has a separable annihilator and $R_\xi$ is scalar. Hence
$$
 D=\ker\ad\xi\oplus\im\ad\xi=B\oplus[\xi,D].
$$
As $\ad z=(\ad\eta)^Q$ and both kernels equal $B$, we have $[z,D]=[\eta,D]=J$. Both summands are $B$-bimodules. Put $S=1+T$ with $T\in\M_m(J)\otimes_K\mathfrak n$. Modulo $\mathfrak n^2$,
$$
 S^{-1}ZS\equiv Z+[\xi I_m,T].
$$
Since $\ad\xi|_J$ is invertible, the vanishing of the $J$-component determines $T$ uniquely, one power of $\mathfrak n$ at a time.
\end{proof}

\step{The mixed equations}
For two blocks $A,C$ of like size let $\HH(A,C)$ be the kernel of the linear equations in position $(1,2)$ at their sum. Insert other blocks to reach an admissible size. By Lemma~\ref{weights} and the restriction argument of \S\ref{sec:equations} the kernel is independent of these blocks. Write
$$
 \bD_{A,C}(H)=[u]\,F\bigl(\bigl(\begin{smallmatrix}A&uH\\0&C\end{smallmatrix}\bigr)\bigr)_{12}
 \qquad\text{and}\qquad \mathcal M(Y)=G(A)Y-YG(C),
$$
using $f$ to evaluate $F$ and suppressing the size. Eliminate the rows independent at $(P,P)$. In the free coordinates $V$ the remaining $r$ rows $M$ vanish at $(P,P)$. Their linear parts for a velocity $v\in V_0$ of the second block are
$$
 (\dd_2 M)_{P,P}(v)H=(\beta_i(H,v))_{i=1}^r . \eqn{mixedrow}
$$
Indeed, insert $H\otimes E_{12}$ and $v\otimes E_{22}$ in \eqref{moments}. Replacing $E_{22}$ by $E_{22}-I_a/a$ adds $-(\beta_i(H,v)+\beta_i(v,H))/a=0$. Varying the first block instead changes the sign.

For $Q=1$ we have $G_m=F_m$, so Lemma~\ref{root} below is immediate. In the rest of this section assume $Q>1$. For independent $A,C$, $\mathcal M$ is invertible by coprimality. We first prove regularity along the diagonal of
$$
 \U(H)=\mathcal M^{\,1-Q}\bD_{A,C}(H)\qquad\text{for }H\in\HH(A,C). \eqn{mixedroot}
$$

Via the first projection we identify the completion at the generic diagonal with $K[[Z]]$, using smooth parameters $Z$ on the second block. Write $A=P$ and $C=C(Z)$. By Lemma~\ref{centraldecomp}, $S^{-1}G(C)S=\eta+\delta\in B[[Z]]$ with $S-1\in J[[Z]]$ and $S(0)=1$. Since $\phi_C(\eta+\delta)=0$ and $\phi_P'(\eta)\ne0$, successive comparison of coefficients shows that $\delta\in E_0[[Z]]$ with linear part $\dd\eta$. Over $E_0$ take parameters $(t,w)$ with $t=\delta$. Put $O=E_0[[t,w]]$ and denote the projection onto $B$ along $J$ by $\Pi$.

\enlargethispage{-0.5\baselineskip}
\begin{lemma}\label{rowroot}
Let $M=M(t,w)$ be the above matrix for $(P,C)$. If $r>0$, the maximal minors of $\bar M=M(0,w)$ have height at least two. If
$$
 \Pi(\bD_{P,C}(H)S)\equiv0\pmod{t^{Q-1}}
 \qquad\text{for all }H\in\ker M\text{ over }O_{(t)}, \eqn{mixedcong}
$$
there is a regular $B$-valued linear row $U$ over $O$ with $\Pi(\bD_{P,C}(H)S)=t^{Q-1}U(H)$ on $\ker M$, and \eqref{mixedroot} is regular at the generic diagonal.
\end{lemma}
\begin{proof}
Let $r>0$ and $V'=\ker\dd\eta\subset V_0\otimes_K E_0$. For each $[\lambda]\in\mathbb P^{r-1}$ the condition $\beta_\lambda(V,v)=0$ on $v\in V'$ has codimension at least $R-1$. Thus by \eqref{mixedrow},
$$
 \operatorname{codim}_{V'}\{v\mid\rk(\dd\bar M)_0(v)<r\}\ge R-1-(r-1)\ge2 .
$$
The nonzero maximal minors of $(\dd\bar M)_0$ are initial forms of minors of $\bar M$. This proves the height assertion.

Put $A_0=E_0[[w]]$ and $N=\coker M^t$. For $r>0$ an integral row $c\bar M$ with $c\in(\Fr A_0)^r$ satisfies
$$
 \textstyle c\in\bigcap\limits_{\operatorname{ht}\mathfrak p=1}(A_0)_{\mathfrak p}^r=A_0^r ,
$$
by a unit minor at each $\mathfrak p$ and normality. Thus $N/tN=\coker\bar M^t$ is torsion free over $A_0$, also for $r=0$. For each coordinate row $f$ of $H\mapsto\Pi(\bD_{P,C}(H)S)$, a unit minor over $O_{(t)}$ and \eqref{mixedcong} imply $[f]\in t^{Q-1}N_{(t)}$. Hence $[f]\in tN$. Write $[f]=t[f_1]$. As $N_{(t)}$ is free, $[f_1]\in t^{Q-2}N_{(t)}$. Repeating this step, we obtain $[f]\in t^{Q-1}N$.

First take $H$ over $K[[Z]]$ and project before changing parameters. Since
$$
 \mathcal M(Y)S=\eta(YS)-(YS)(\eta+\delta),
$$
the transformed operator is invertible on $J[[Z]]$ and is $-t$ on $B[[Z]]$. The projected row already lies in $B[[Z]]$ over $E_0[[Z]]$, so \eqref{mixedcong} suffices. On extending the mixed system to $E_0$, this projection uses multiplication $E_0\otimes_K E_0\to E_0$. In $\End_B(D_B)$ this amounts to $T\mapsto\Pi T|_B$, a right $B$-linear map determined by $\Pi T(1)$. This also describes \eqref{mixedcong} on $E_0$-linear combinations. Regularity therefore descends by faithful flatness of the completion (see \cite[Tag 00MC]{Stacks}).
\end{proof}

\step{A cyclic deformation}
Take independent tuples $w_i$ and independent scalars $c_i$ indexed modulo $a$, and put
$$
 \Lambda_0=(\Fr E_0[[w_1,\ldots,w_a]])(c_1,\ldots,c_a),\quad
 P_i=C(c_it,w_i)\quad\text{and}\quad P_\circ=\diag(P_i).
$$
Combine rotation of the positions with the automorphism $w_i\mapsto w_{i+1}$, $c_i\mapsto c_{i+1}$, so that $P_\circ$ is fixed. For $i\ne j$ the mixed rows at $(P_i,P_j)$ have full rank over $\Lambda_0[[t]]$. Indeed at $t=0$ we may first set $w_i=0$ and apply Lemma~\ref{rowroot}. Choose a pivot for $(P_1,P_2)$ depending only on this pair and valid also at $t=w_1=0$. Transport the kernel basis by rotation. In positions $(i,i+1)$ take generic $H_i\in\HH(P_i,P_{i+1})$ with independent free coordinates permuted by rotation. Let $H$ have these entries and zeros elsewhere, and let $\Lambda$ be the extension of $\Lambda_0$ by the free coordinates. Then $B_\Lambda=B\otimes_{E_0}\Lambda$ is division, since $\Lambda$ embeds in an iterated Laurent series field over $E_0$ and central Laurent series over $B$ form a division ring.

\begin{lemma}\label{cyclicarc}
For a primitive $a$th root $\omega$ put $\Delta=\diag(1,\omega^{-1},\ldots,\omega^{1-a})$. There is a rotation invariant arc
$$
 A(t,u)=P_\circ+uH+O(u^2)\in X_a(\Lambda[[t,u]])
 \qquad\text{with}\qquad A(t,\omega u)=\Delta A(t,u)\Delta^{-1}.
$$
\end{lemma}
\begin{proof}
At $P^{(a)}$ split $I/\m I\to(I+\m^2)/\m^2$ by torus weights, where $I=I(X_a)$. As $p\nmid a$, we may average the splitting and the lifts over the rotations. After linear elimination Lemma~\ref{weights} leaves $r$ equations of each off-diagonal weight and $h_0=r(a-1)$ of weight zero, with initial quadrics \eqref{moments}.

Set the free diagonal coordinates equal to those of $P_\circ$ over $E_0[c_1,\ldots,c_a][[w_1,\ldots,w_a,t]]$. Over $\Lambda[[t]]$ solve the off-diagonal equations using the unit minors above. Choose the pivots in positions $(i,j)$ by rotation on each orbit, so both actions are preserved. Denote the free variables there by $X_{ij}$. As $P_\circ\in X_a$ and the $h_0$ residual equations $D_0$ have weight zero,
$$
 \textstyle D_0\equiv\sum_{i<j}D_{ij}(X_{ij},X_{ji})\pmod{(X_{ij}\mid i\ne j)^3}.
$$
Each $D_{ij}$ is the restriction of the corresponding quadratic term at $P_\circ$ to $\HH(P_i,P_j)\times\HH(P_j,P_i)$.

Suppose $r>0$ and set $t=0$. Before restriction to the mixed kernels let $B_i(\lambda,w)$ pair $(i,i+1)$ with $(i+1,i)$ in a combination of the $h_0$ quadrics. By \eqref{moments} the coefficients are tuples $\lambda=(\lambda_i)\in(\overline E_0^{\,r})^a$ modulo constant tuples. For $H',J'\in V_0$,
$$
 B_i(\lambda,0)(H',J')
 =\beta_{\lambda_i}(H',J')+\beta_{\lambda_{i+1}}(J',H')
 =\beta_{\lambda_i-\lambda_{i+1}}(H',J').
$$
Thus $\max_i\rk B_i(\lambda,0)\ge R$ for each nonzero class. The closed locus
$$
 \{(w,[\lambda])\mid\rk B_i(\lambda,w)<R\ \text{for all }i\},
 \qquad\text{where }[\lambda]\in\mathbb P^{h_0-1},
$$
has closed projection missing $w=0$. Hence for generic $w$ some pairing has rank at least $R-2r$ on the two mixed kernels, each of codimension $r$.

Let $M_H$ pair $H$ with the reverse positions. At $t=0$ the condition $\lambda^tM_H=0$ for fixed $[\lambda]$ has codimension at least $R-2r$ in $H$. Varying $[\lambda]$ yields
$$
 \operatorname{codim}\{H\mid\rk M_H<h_0\}\ge R-2r-(h_0-1)>0 .
$$
Thus $M_H$ has a unit maximal minor over $\Lambda[[t]]$. For $r=0$ this is vacuous.

Identify free linear coordinates with the mixed kernels. Substitute $uH$ in the forward positions and $u^{a-1}J'$ in the reverse positions, setting the others equal to zero. All compositions now converge $u$-adically. Conjugation by $\Delta$ corresponds to $u\mapsto\omega u$, so only powers of $u^a$ occur in $D_0$ and
$$
 u^{-a}D_0\equiv D_a(H)+M_HJ'\pmod{u^a}.
$$
Indeed $2a-2>a$, so a term of degree $a$ involving $J'$ pairs one reverse entry with one forward entry. Let $T_H$ be the average of a right inverse of $M_H$ over the rotations and put $J'=T_H Z$. Then $D_0=0$ determines $Z$ successively in $\Lambda[[t,u^a]]$ from $Z(t,0)=-D_a(H)$, and $J'$ is invariant by uniqueness. Reversing both eliminations proves the lemma.
\end{proof}

\Needspace{6\baselineskip}
\begin{lemma}\label{mixedval}
The congruence \eqref{mixedcong} holds.
\end{lemma}
\begin{proof}
On $D_B^a=B^a\oplus J^a$ denote left and right multiplication by $L$ and $R$, respectively. For the arc of Lemma~\ref{cyclicarc} put
$$
 S_i=S(c_it,w_i),\qquad S_\circ=\diag(S_i)\qquad\text{and}\qquad
 T=L_{S_\circ^{-1}F_a(A)S_\circ}-R_z .
$$
At $u=0$, $T_{12}=T_{21}=0$ and $T_{11}=\diag((c_it)^Q)$. Also $T_{22}$ is a unit. Indeed at $t=u=0$ it is defined before passage to fractions in the $w_i$, and at $w_i=0$ for all $i$ it acts on $J^a$ by $\ad z$. There is a unique invariant graph with matrix $L'$ vanishing at the origin. In fact, in
$$
 T_{21}+T_{22}L'=L'(T_{11}+T_{12}L')
$$
the linear operator at the origin is left multiplication by $T_{22}(0,0)$. Thus $L'(t,0)=0$ and the restriction in the first coordinates is $W=T_{11}+T_{12}L'\equiv T_{11}\bmod u^2$.

The substitution $t_i\mapsto c_it$ is injective on the joint power series ring, by comparison of homogeneous terms in the $t_i$. Thus at $u=0$ the blocks are independent and $\phi$ is separable. Over $\Fr(\Lambda[[t,u]])$, $L_{S_\circ^{-1}G_a(A)S_\circ}$ is therefore a polynomial in $T$ and preserves the graph. On this graph put
$$
 N=L_{S_\circ^{-1}G_a(A)S_\circ}-R_\eta ,
 \qquad\text{so}\qquad N^Q=W
$$
since the two actions commute.

Put $u=st$ in $B_\Lambda((s))((t))$. This substitution is injective and takes total degree order to $t$-order. Write
$$
 N(t,st)=t^j(C_j(s)+O(t)),\qquad C_j(s)=s^l(C'+O(s)),\qquad C'\ne0 .
$$
By uniqueness the graph respects both symmetries, as does $N$ by the polynomial expression. Since $\Delta C'\Delta^{-1}=\omega^lC'$, we have $C'_{ik}=0$ unless $k-i\equiv l\bmod a$. Rotation acts transitively on these $a$ positions, so all $a$ entries lie in $B_\Lambda^\times$. Hence $C'$ is invertible. As $C_j(s)^Q$ has leading coefficient $(C')^Q\ne0$,
$$
 1\le\ord_{(t,u)}W=\ord_t W(t,st)=Qj\le\ord_t W(t,0)=Q .
$$
Thus $j=1$ and $W$ has order $Q$.

In particular entry $(1,2)$ of $[u]W$, obtained from $S_1^{-1}\bD_{P_1,P_2}(H_1)S_2$ by restriction and projection, is divisible by $t^{Q-1}$. Only the first two blocks and their mixed pivot occur. Clearing this pivot leaves coefficients in $E_0[[w_1,w_2]][c_1,c_2][[t]]$ for each free coordinate. Set $w_1=0$, $c_1=0$, $c_2=1$. The pivot remains a unit over $\Fr(E_0[[w_2]])[[t]]$. By linearity, \eqref{mixedcong} holds over this completion of $O_{(t)}$, hence over $O_{(t)}$.
\end{proof}

\step{Passage along the diagonal}
We shall use the calculation at the generic diagonal at each retained size, on any form and after extension of constants. Let $O$ be the local ring at that diagonal. The mixed kernel in the free module of columns is $\HH_{\Fr O}\cap O^N$, where $N$ is the number of columns. After a common splitting the rational kernels agree by \S\ref{sec:equations}. The map
$$
 \HH\longrightarrow\coker\mathcal M^{Q-1},\qquad H\longmapsto[\bD(H)]
$$
is compatible with the change of splitting since $F$ and $G$ commute with conjugation. Extension of constants induces a flat local map at the generic diagonal by geometric integrality. Hence it preserves the kernel, and by faithful flatness the vanishing of the displayed map descends.

\begin{lemma}\label{diagroot}
Let $k'$ be the field of constants on such a form $X$ and let $x'$ lie on its normal open. Suppose $\phi$ has unit discriminant at $x'$ and $f_0(G)$ is invertible there for every $0\ne f_0\in k'[T]$. Then \eqref{mixedroot} is regular at $(x',x')$ on all local sections of the mixed kernel.
\end{lemma}
\begin{proof}
Put $O=\mathcal O_{X,x'}$ and let $\rho:O\otimes_{k'}O\to O$ be multiplication. Set
$$
 S=(O\otimes_{k'}O)_{\rho^{-1}(\m_{x'})}\qquad\text{and}\qquad
 \mathfrak d=(\ker\rho)S .
$$
By Lemmas~\ref{rowroot} and~\ref{mixedval} it suffices to show that $\coker\mathcal M^j\to(\coker\mathcal M^j)_{\mathfrak d}$ is injective for $j=Q-1$. Indeed, for a local mixed section $H$ the class of $\bD(H)$ vanishes at $\mathfrak d$ by the generic calculation.

Let $U$ be the underlying free $O$-module of the ambient algebra and $V'=U^\vee$. Use the left regular representation. On the full matrix space $(U\otimes_{k'}V')_S$, $\mathcal M$ is injective by generic coprimality. Thus
$$
 \im\mathcal M^i/\im\mathcal M^{i+1}\simeq M:=\coker\mathcal M\qquad\text{for every }i\ge0,
$$
so it suffices to treat $M$. The powers $1,G,\ldots,G^{\deg\phi-1}$ remain independent generically after change of form, whence $A'=O[G]\simeq O[T]/(\phi)$ is finite \'etale. By Cayley--Hamilton, $f_0(G)\in(A')^\times$ for each $0\ne f_0\in k'[T]$. Thus $U,V'$ are vector spaces over $k'(T)$, with the dual action on $V'$. Balancing for $T$ is then equivalent to balancing for $k'(T)$, so
$$
 M=(U\otimes_{k'(T)}V')_S .
$$

Write $A'=\prod_i A_i$ with $A_i$ normal domains, $J_i=\Fr A_i$, and let $L_i$ be the relative algebraic closure of $k'(T)$ in $J_i$. Geometric integrality of $X$ and \'etaleness imply that $J_i/k'$ is separably generated, even for imperfect $k'$. Also $\dd T\ne0$ on each component by the calculation of $\dd\eta$ and scalar extension. Hence $T$ extends to a separating transcendence basis. Thus $L_i/k'(T)$ is finite separable, $J_i/L_i$ is regular and $L_i\subseteq A_i$ by normality.

For $C'=\prod_iL_i$, the kernel $I$ of multiplication in $C'\otimes_{k'(T)}C'$ satisfies $I^2=I$ by separability. Since elements of $C'$ are polynomials in $G$ over $O$ and the two actions of $G$ agree on $M$,
$$
 IM\subseteq\mathfrak d M,\qquad\text{so}\qquad IM=I^2M\subseteq\mathfrak d IM .
$$
Thus $IM=0$ by Nakayama's lemma. Writing $U_i,V'_i$ for the $A_i$-components, we get
$$
 \textstyle M=\bigoplus_i(U_i\otimes_{L_i}V'_i)_S .
$$
Both $U_i$ and $V'_i$ are torsion free over $A_i$, as is seen over $\Fr O$. Hence $U_i\otimes_{L_i}V'_i$ embeds in a sum of copies of $J_i\otimes_{L_i}J_i$, which is a domain by regularity (see \cite[Tag 09P9]{Stacks}). For $s\in S\setminus\mathfrak d$ the image of $s$ under multiplication is $\rho(s)\ne0$ in each $J_i$. Thus $M\to M_{\mathfrak d}$ is injective.

Finally, write $L_d,R_v$ for left and right multiplication in the ambient algebra. If $\mathcal M^j(Y)=L_d$ on the full matrix space, then
$$
 \mathcal M^j([Y,R_v])=[L_d,R_v]=0\qquad\text{for every }v ,
$$
since the two left multiplications defining $\mathcal M$ commute with $R_v$. Thus $[Y,R_v]=0$, so $Y(v)=Y(1)v$ and $Y=L_{Y(1)}$.
\end{proof}

\begin{lemma}\label{root}
For every $m$, $G_m$ is regular at $P^{(m)}$. The direct sum identities hold wherever both sides are regular.
\end{lemma}
\begin{proof}
We may assume $m>1$ and $Q>1$.

\step{A unit}
In Lemma~\ref{rowroot} take $H=C-P$. Conjugation by $1+uE_{12}$ shows that $H\in\HH(P,C)$ and $\bD(H)=F(C)-F(P)$. Since $\Pi S=1$ and $\Pi([S,z])=0$,
$$
 \Pi((F(C)-F(P))S)=t^Q\qquad\text{and}\qquad U(C-P)=t .
$$
Thus the constant part of $U$ on $V_0$ is $\dd\eta$. If $U$ vanished on the generic kernel at $t=0$, its coordinate rows there would lie in the integral row span of $\bar M$ by Lemma~\ref{rowroot}, hence vanish at the origin. Choose a direction in $\HH(P,C(0,w))$ with value $U_0\ne0$. This is a unit in $B\otimes_{E_0}\Fr(E_0[[w]])$ by the Laurent series argument above.

\step{The two blocks}
Let $R_K$ be the completion at $P^{(m)}$ over $K$, with universal block $A$. Then $R'=E_0\otimes_K R_K$ is a local domain by the geometric tangent cone of \S\ref{sec:equations}. Write $\m$ for its maximal ideal. By Lemma~\ref{centraldecomp} choose $S_A\equiv1$ with $S_A-1$ in the $J$-summand so that $S_A^{-1}F_m(A)S_A$ lies in $\M_m(B)\otimes_K R_K$. The conjugate of $G_m(A)$ lies in the same summand over $\Fr R_K$, since it commutes with the former and the commutator operator on the $J$-summand is invertible. Under $\M_m(B)\otimes_K R_K=\M_m(B)\otimes_{E_0}R'$ write
$$
 S_A^{-1}F_m(A)S_A=\eta^Q I+W\quad\text{and}\quad
 S_A^{-1}G_m(A)S_A=\eta I+\Theta,\qquad W=\Theta^Q\equiv0\bmod\m .
$$
This identification is restriction to $B^m$ in $D_B^m$, using multiplication $E_0\otimes_K E_0\to E_0$. It persists over fractions since $E_0\otimes_K\Fr R_K$ is a finite domain over $\Fr R_K$. Thus regularity of $\Theta$ over $R'$ tests all entries over $R_K$.

Take $C_*=C(t,w)\oplus C_2\oplus\cdots\oplus C_m$ with $C_i=C(t_i,w_i)$ independent copies in parameters $v=(t_i,w_i)_{i=2}^m$. Its generic image $x'$ lies on the normal open near $P^{(m)}$. Since the blocks are independent generic points over $E_0$, $\phi$ at $x'$ is separable and prime to every nonzero polynomial over $E_0$. Lemma~\ref{diagroot} applies at size $nm$ with $k'=E_0$. Put
$$
 T_0=R'[[w,v]],\qquad T_1=T_0[[t]]\qquad\text{and}\qquad
 \mathfrak p=(\m,t)T_1 .
$$

\step{Mixed columns}
Choose the $\mu m^2$ mixed equations near the full repetition by weights for the small positions as in Lemma~\ref{weights}, inserting fixed copies of $P^{(m)}$ as needed. At $(A,C_*)$ modulo $\mathfrak p$ the weights separate the equations into $m^2$ systems, one for each pair of blocks. By the restriction argument of \S\ref{sec:equations} each has the same row span as at size $a$, hence full row rank by Lemma~\ref{rowroot}. Choose a pivot $D_1$ with $\det D_1\notin\mathfrak p$ after evaluation. For each free column $c_j$ take
$$
 (-\operatorname{adj}(D_1)c_j,\,(\det D_1)e_j).
$$
These are actual kernel sections at $(x',x')$ since the full repetition is a specialization of $(x',x')$. No division by the pivot is needed. Evaluated at $(A,C_*)$ and reduced modulo $\mathfrak p$, they form a basis over $\Fr(T_1/\mathfrak p)$. Combine them over $T_1$ to lift the direction with value $U_0$ in each position $(i,1)$ separately, clearing a common scalar denominator $b_0\notin\mathfrak p$. Denote the resulting columns by $H_i$.

Let $\iota:B\to D_B^m$ be inclusion in the first position followed by $S(t,w)$ there, and $\pi:D_B^m\to B^m$ projection. Form $V(t)=\sum_{j\ge0}V_jt^j$ with columns
$$
 V_{\bullet i}=\pi S_A^{-1}\bD_{A,C_*}(H_i)\iota .
$$
At $A=P^{(m)}$ the first source position uses only $C(t,w)$. On each pair the projected row is $t^{Q-1}U$ by Lemma~\ref{rowroot}. Thus the coefficient of $t^{Q-1}$ depends only on the chosen directions modulo $\mathfrak p$, and
$$
 V(t)\equiv t^{Q-1}\bar b_0\diag(U_0,\ldots,U_0)\pmod{(\m,t^Q)},
 \qquad\text{where }\bar b_0=b_0\bmod\mathfrak p .
$$
Apply Lemma~\ref{diagroot} to the original sections before taking combinations. Since $\mathcal M\bD(H)=\mathcal M^Q\U(H)$ and $\mathcal M^Q(Y)=F_m(A)Y-YF_m(C_*)$, the identities $G_m(C_*)\iota=\iota(\eta+t)$ and $\pi S_A^{-1}G_m(A)=(\eta I+\Theta)\pi S_A^{-1}$ imply
$$
 d(t)(\Theta-tI)V(t)=(W-t^QI)Y(t). \eqn{rootcolumns}
$$
Here $d\in T_1$ clears the denominators in \eqref{mixedroot} for the original sections before projection. On an affine open about the repetition choose a common denominator outside the prime of $(x',x')$. Thus $Y$ is regular and $d|_{A=C_*}\ne0$. Choose $0\ne e\in R'$ separately with $e\Theta$ regular. Then $e$ times \eqref{rootcolumns} holds over $T_1$.

\step{Reduction modulo $t^QI-W$}
Let $\mathcal N$ be the cokernel of $t^QI-W$ on columns over $B\otimes_{E_0}T_1$. It is free of rank $Qmb_F^2$ over $T_0$, represented by columns of degree $<Q$. Indeed the remainder of $V$ is
$$
 \textstyle \sum_{i<Q}t^i M_i,\qquad\text{where}\qquad M_i=\sum_{j\ge0}W^jV_{Qj+i}.
$$
The quotient has coefficient $\sum_{j\ge0}W^jV_{k+Q(j+1)}$ in degree $k$, converging since $W\equiv0\bmod\m$. Uniqueness follows from $Z_j=WZ_{j+Q}$ for any quotient $Z$ whose product has degree $<Q$.

To test $d$ on $\mathcal N$, specialize $A$ to $h\diag(C(t_i,w_i))h^{-1}$ for independent parameters and generic $h\in\GL_m$. By uniqueness of the conjugation,
$$
 \textstyle W\longmapsto h\diag(t_i^Q)h^{-1}
 \qquad\text{and}\qquad
 \det(d|_{\mathcal N})\longmapsto\prod_i d(t_i)^{Qb_F^2},
$$
the second formula following from the filtration by powers of $t-t_i$ on the $i$th summand modulo $(t-t_i)^Q$. Each $d(t_i)\ne0$, since specializing $h$ to a permutation moving $i$ to the first position and identifying parameters recovers $A=C_*$. Only $W$, $d$ and the endomorphism of the free module are specialized, all over the same power series domain over $E_0[h,1/\det h]$.

As $[e\Theta,W]=0$, $e\Theta$ acts on $\mathcal N$. Reduce $e$ times \eqref{rootcolumns} in $\mathcal N$ and cancel $d,e$ over $\Fr T_0$. Then
$$
 (\Theta-tI)V=0\quad\text{in }\mathcal N\otimes_{T_0}\Fr T_0,
 \qquad\text{so}\qquad \Theta M_{Q-1}=M_{Q-2}
$$
by comparison at $t^{Q-1}$, also for $Q=2$. Since $M_{Q-1}\equiv V_{Q-1}\bmod\m$, the congruence for $V$ makes left multiplication by $M_{Q-1}$ invertible over $(T_0)_{\m T_0}$. Hence $\Theta=M_{Q-2}M_{Q-1}^{-1}$ is regular there. Faithful flatness of $R'\to(T_0)_{\m T_0}$ and of completion proves regularity of $G_m$. The sum identities extend by density.
\end{proof}

\section{The centralizer and the rank of the new forms}\label{sec:forms}

Let $N$ be a splitting field of $\phi$ over $K$ containing $E_0=K(\eta)$. Put
$$
 \textstyle H=\prod_{\rho}(T-\rho),\qquad\text{where }\ \phi(\rho)=0
 \quad\text{and}\quad \rho\text{ is algebraic over }\kappa(\eta).
$$
Thus $H$ is the largest monic divisor of $\phi$ with coefficients algebraic over $\kappa(\eta)$. If $c\in E_0$ and $\kappa(c)$ and $\kappa(\eta)$ have the same algebraic closure in $N$, then $\operatorname{Gal}(N/K(c))$ permutes the indicated roots. Hence $H\in K(c)[T]$, in particular $H\in E_0[T]$.

Since $H(\eta)=0$, $H'(\eta)\ne0$ and $\dd\eta\ne0$, some coefficient $g$ of $H$ has $\dd g\ne0$. The coefficients are separable over $\kappa(\eta)$ since $\eta$ belongs to a separating transcendence basis of $E_0/\kappa$. As $g$ and $\eta$ are transcendental over $\kappa$ and algebraic over one another, $H\in K(g)[T]$.

\begin{lemma}\label{choose}
After a further increase of the degree, $\deg H$ is constant. Its coefficients, evaluated at $G_m$, are regular near $P^{(m)}$ and respect direct sums. One can choose the same coefficient $g$ at all subsequent degrees so that
$$
 \dd g\ne0,\qquad \Gamma(\eta,g)=0\qquad\text{and}\qquad
 \Gamma_1(\eta,g)\Gamma_2(\eta,g)\ne0
$$
for a fixed irreducible $\Gamma\in\kappa[T,U]$ with partial derivatives $\Gamma_1,\Gamma_2$.
\end{lemma}
\begin{proof}
Let $O$ be the local ring of $X_m$ at a sum of independent blocks or at $P^{(m)}$. Using the class $\xi$ of $T$ for the enlarged $\eta$, put
$$
 \textstyle A=O[T]/(\phi_m),\qquad H_m(T')=\sum_i c_i\,{T'}^i\quad\text{and}\quad
 A'=A[c_i\mid i]\subseteq A\otimes_O\Fr O .
$$
Compute $H_m$ on the division form. After a common splitting, use on each component the image of $\xi$ and all the roots of $\phi_m$. Extending the constants algebraically does not change which roots are algebraic over $\kappa(\xi)$. Thus the Galois action permutes the factors compatibly with the components, and the $c_i$ descend to $A\otimes_O\Fr O$. Since $H_m\mid\phi_m$ and both are monic, the $c_i$ are integral over $O$. Hence $A'$ is finite over $A$.

For every maximal ideal $\mathfrak q$ of $A$, $\bar\xi$ is transcendental over $\kappa$, whence $\kappa(\xi)\subseteq A$. The projections of each $c_i$ on the field factors of $A\otimes_O\Fr O$ are separable algebraic over $\kappa(\xi)$. Thus $L'=\kappa(\xi)[c_i\mid i]$ is a finite \'etale $\kappa(\xi)$-algebra. The discriminant of $H_m$ is nonzero on each factor. Hence, using monic division for the second assertion,
$$
 \operatorname{disc}H_m\in (L')^\times\subseteq(A')^\times
 \qquad\text{and}\qquad H_m\mid\phi_m\ \text{in }A'[T'].
$$
At a geometric point over $\mathfrak q$ choose the block $i$ with $\phi_i(\bar\xi)=0$. At a repetition $\bar H_m\mid\phi_i^m$ and $\bar H_m$ is squarefree. For independent blocks,
$$
 \textstyle \bar H_m\mid\prod_j\phi_j\qquad\text{and}\qquad
 \gcd(\bar H_m,\phi_j)=1\quad\text{whenever }j\ne i.
$$
Indeed, a common root would be algebraic over both $\kappa(\bar\xi)$ and the independent $j$th block field, hence over the splitting constants, contrary to \S\ref{sec:root}. Thus in either case $\bar H_m\mid\phi_i$, whence $\bar H_m\mid H_i$ by definition. Hence $\deg H_m\le\deg H_i$. Choose a degree at which $\deg H$ is least. Equality then holds at all subsequent degrees, so $\bar H_m=H_i$.

The surjection $L'\otimes_{\kappa(\xi)}\kappa(\mathfrak q)\twoheadrightarrow A'/\mathfrak q A'\ne0$ shows that the quotient is reduced. Since $\bar H_m=H_i$ fixes the $\bar c_i$ at every geometric point, $A'/\mathfrak q A'=\kappa(\mathfrak q)$. Hence $A'=A$ by Nakayama's lemma applied to $A'/A$. Evaluate at $G_m$ and apply Lemma~\ref{root}. The sum identities extend by density.

After stabilization choose $g$ with $\dd g\ne0$. Every later irreducible relation specializes to one for $(\eta,g)$, hence is a scalar multiple of its irreducible relation $\Gamma$. Since
$$
 \Gamma_1(\eta,g)\,\dd\eta+\Gamma_2(\eta,g)\,\dd g=0
 \qquad\text{and}\qquad \dd\eta,\dd g\ne0 ,
$$
vanishing of either partial would force $\Gamma\mid\Gamma_1,\Gamma_2$, so $\Gamma_1=\Gamma_2=0$ as polynomials, impossible over the perfect field $\kappa$. By specialization both values remain nonzero, whence $\dd g\ne0$ at every later degree.
\end{proof}

Denote the selected map by $g_m$ and write $g=g_1(P)$. As for $F$ in \S\ref{sec:root}, we may assume that
$$
 E=K(g),\qquad s=[E:K],\qquad \Phi=\Irr_K(g)
 \quad\text{and}\quad \chi_g=\Phi^b,\quad b=n/s ,
$$
with $b$ constant. Indeed, at a sum of independent blocks the block polynomials are pairwise coprime since $g$ is transcendental over $\kappa$. The multiplicity at the enlarged degree therefore divides $b$ as in \S\ref{sec:root}. Once $b$ is least, $\Phi_m(g_m)=0$ with $\deg\Phi_m=sm$, and $\Phi_m$ is regular near $P^{(m)}$ by coefficient comparison. The bounds \eqref{initialbounds} hold throughout, so $R>2(s+r)$.

\step{The trace pairing}
Choose a separating transcendence basis $u_1,\ldots,u_e$ of $K/\kappa$ with $\partial g/\partial u_1\ne0$. The translation $u_1\mapsto u_1+t$, $u_i\mapsto u_i+X_i$ for $i>1$ extends uniquely to a map $E\to E[[t,X]]$ reducing to the identity, by separability. The displacement of $g$ has the form
$$
 \delta=U(t,X)(t-\lambda(X)),\qquad U(0,0)\ne0\quad\text{and}\quad\lambda(0)=0 .
$$

\Needspace{9\baselineskip}
\begin{lemma}\label{tracelemma}
The coefficients of $\lambda$ generate $E$ over $K$. Let $K'/K$ be a field extension with $E'=E\otimes_K K'$ a field. Put $R=K'[[t,X]]$, $S=E'[[t,X]]$ and $\mathfrak q=\delta S\cap R$. For $D_0\in S$ we have
$$
 \Tr_{\Fr S/\Fr R}(D_0/\delta)\in R_{\mathfrak q}
 \quad\Longrightarrow\quad D_0\in\delta S. \eqn{tracetest}
$$
\end{lemma}
\begin{proof}
Put $M=K([X^\alpha]\lambda\mid\alpha)$. Substitution of $t=\lambda(X)$ in the translation defines $\sigma:E\to E[[X]]$ with $\sigma(g)=g$. Since $\sigma(K)\subseteq M[[X]]$ and $M/K$ is separable, uniqueness of the lifts implies $\sigma(M)\subseteq M[[X]]$. For $P_0=\Irr_M(g)$ we have $(\sigma P_0)(g)=0$. The lower powers of $g$ are independent over $M[[X]]$, so $\sigma P_0=P_0$.

Some coefficient $c_0$ of $P_0$ is transcendental over $\kappa$. Since $\sigma$ fixes $g,c_0$ and $X_i=\sigma(u_i)-u_i$ for $i>1$,
$$
 e-1\le\td_E E\sigma(E)\le\td_{\kappa(g,c_0)}E .
$$
Thus $c_0$ is algebraic over $\kappa(g)$. The rule for $H$ applied with $\kappa(c_0)$ puts $H$ in $K(c_0)[T]\subseteq M[T]$. Hence $g\in M$ and $M=E$.

The coefficients of $\lambda$ therefore generate $E'$ over $K'$. Let $N$ be a normal closure of $E'/K'$ and let $\tau$ run through the $K'$-embeddings of $E'$ in $N$. Since $\Fr S=E'\otimes_{K'}\Fr R$, we have
$$
 \textstyle \Tr_{\Fr S/\Fr R}(D_0/\delta)=\sum_\tau\frac{\tau D_0}{\tau\delta},
 \qquad\text{where }\ \tau\delta=(\tau U)(t-\tau\lambda).
$$
The $\tau\lambda$ are pairwise distinct. Hence in $N[[t,X]]_{(t-\lambda)}$ all denominators with $\tau\ne\id$ are units. This ring contains $R_{\mathfrak q}$ since $(t-\lambda)N[[t,X]]\cap R=\mathfrak q$. Under the hypothesis of \eqref{tracetest}, $D_0/\delta$ therefore belongs to it. Thus $D_0(\lambda(X),X)=0$, so $D_0\in\delta S$.
\end{proof}

\step{Conjugation into the centralizer}
Apply Lemma~\ref{centraldecomp} with $g,E$ in place of $z,E_0$. Write
$$
 B=C_D(E),\qquad J=[g,D],\qquad D=B\oplus J\quad\text{and}\quad [B:E]=b^2 .
$$
Let $\Pi$ be projection onto $B$ along $J$ and put $\St|_B=0$, $\St|_J=(\ad g|_J)^{-1}$. By cyclic invariance of the reduced trace, $B\perp J$ and $\St^*=-\St$. Extend both maps entrywise to matrices.

Let $(\mathcal O,\m)$ now denote the completed local ring of $X_m$ over $K$ at $P^{(m)}$ and put $\mathcal O_E=\mathcal O\otimes_K E$. Suppress $I_m$ in scalar matrices. For $g_m=g+U$ we have
$$
 (g+U)(1+T)=(1+T)(g+W),\qquad
 T\in\M_m(J)\otimes_K\m\quad\text{and}\quad W\in\M_m(B)\otimes_K\m .
$$
As $\Pi(TW)=0$, $T\equiv-\St(U)\bmod\m^2$ and
$$
 W\equiv\Pi(U-U\St(U))\pmod{\m^3},\qquad
 Z=b^{-1}(\trd_{B/E}\otimes\id)W . \eqn{centralexp}
$$
The same formulas apply to a product of separable fields with common multiplicity $b$. On a reduced base where the minimal polynomial stays separable of fixed degree with this multiplicity, the centralizer theorem on each factor shows that $\ad g$ has constant rank. A full rank minor splits its kernel and image locally. These are complementary on each fiber, so $\Pi$ and $\St$ vary regularly.

\begin{lemma}\label{powers}
For $C=g+W$ we have $\mathcal O[C]=\mathcal O_E[W]$ and, over $\mathcal O_E$,
$$
 1\wedge W\wedge\cdots\wedge W^m=0 . \eqn{powerbound}
$$
Let $\mathcal O\to\mathcal O'$ be a continuous local $K$-map to a complete Noetherian local ring with residue field $K$. If a monic deformation of $\Phi$ of degree $s$ annihilates $C$ over $\mathcal O'$, then $\mathcal O'[C]=\mathcal O'\otimes_K E$.
\end{lemma}
\begin{proof}
Since $\Phi_m(C)=0$, $\mathcal O[C]$ is finite over $\mathcal O$. Choose $a_0\in K[T]$ with $a_0\Phi'\equiv1\bmod\Phi$. Put
$$
 C_0=C\quad\text{and}\quad C_{i+1}=C_i-a_0(C_i)\Phi(C_i).
$$
As $C_i$ commutes with $g$, $C_i-g\in\m^j$ entrywise implies $C_{i+1}-g\in\m^{2j}$. By Krull intersection $\mathcal O[C]$ is closed in the finite ambient module. Thus $g\in \mathcal O[C]$ and $\mathcal O[C]=\mathcal O_E[W]$. The tangent cone is geometrically integral, so $\mathcal O_E$ is a domain and $[\Fr \mathcal O_E:\Fr \mathcal O]=s$. Over $\Fr \mathcal O$ the algebra generated by $C$ has dimension at most $sm$. Hence over $\Fr \mathcal O_E$ the powers $1,W,\ldots,W^m$ are dependent, proving \eqref{powerbound}.

The iteration also puts $g\in\mathcal O'[C]$. Under the stated hypothesis,
$$
 (1,g,\ldots,g^{s-1})=(1,C,\ldots,C^{s-1})U
 \qquad\text{for some }U\in\M_s(\mathcal O').
$$
Since $\bar C=g$ and $[K(g):K]=s$, $\bar U=I_s$. Thus $U$ is invertible and $\mathcal O'[C]=\mathcal O'[g]=\mathcal O'\otimes_K E$, even if $\mathcal O'$ has nilpotents.
\end{proof}

\step{The first variation}
For $v\in V_0=T_PX_1$ let $\partial_v$ be the corresponding derivation of $K/\kappa$, extended to $E$. Applying $\Pi$ to the derivative of $\Phi(g)=0$, we obtain
$$
 L(v):=\Pi\,\dd g_P(v)=-\Phi'(g)^{-1}(\partial_v\Phi)(g)=\partial_v g .
$$
Here $\partial_v$ acts on the coefficients of $\Phi$. Since $\dd g\ne0$ and $E/K$ is separable, we can choose $w_0\in V_0$ with $L(w_0)=u_0\ne0$ and put $W_0=\ker(L|_{V_0})$.

\begin{lemma}\label{scalar}
There is a unique $K$-linear extension $L:V\to E$ such that for all $m$,
$$
 \dd W(X)=(L\otimes\id)(X)\qquad\text{for }X\in T_{P^{(m)}}X_m .
$$
\end{lemma}
\begin{proof}
For $m>1$, conjugation on the second factor yields a map $A:V\to B$ such that
$$
 \dd W(H\otimes C)=A(H)\otimes C\qquad\text{for }H\in V\text{ and }C\in\slm_m.
$$
Indeed this holds for $C=E_{12}$ by weights and its conjugates span $\slm_m$. Repetition to a common size shows that $A$ is independent of $m$. By direct sums $A|_{V_0}=L|_{V_0}$.

For general $v\in V_0$ the forms $\beta_i(v,-)$ are independent on $W_0$. In fact, for fixed $0\ne\lambda$ the condition $\beta_\lambda(v,W_0)=0$ has codimension at least $R-s$. Allowing $[\lambda]$ to vary leaves codimension at least $R-s-r+1>1$. By openness the same independence holds for general $H\in V$. Thus we may choose $J_0\in w_0+W_0$ with $\beta_i(H,J_0)=0$ for all $i$.

Take $m=a$. By smoothness lift $J_0,-J_0$ to arcs at $P$. Their direct sum with $m-2$ constant blocks puts $J_0\otimes\diag(1,-1,0,\ldots,0)$ on the tangent cone. Since the square of this diagonal matrix is nonscalar, $\beta_i(J_0,J_0)=0$ even in characteristic two. Hence by skew symmetry and $E_{1m}^2=0$ the cone contains
$$
 \textstyle X=H\otimes E_{1m}+J_0\otimes S,\qquad\text{where}\quad S=\sum_{j<m}E_{j+1,j}.
$$
Put $N=\dd W(X)=A(H)\otimes E_{1m}+u_0\otimes S$. Since $W\equiv0\bmod\m$, the terms of degree $1+\cdots+m$ in \eqref{powerbound} at $X$ are the maximal minors of $1,N,\ldots,N^m$. Thus these powers are dependent over $E$. On the first standard column,
$$
 N^je_1=u_0^je_{j+1}\quad\text{for }0\le j<m\qquad\text{and}\qquad N^me_1=u_0^{m-1}A(H)e_1.
$$
The first $m$ powers are independent. Comparing first entries in $N^me_1=\sum_{j<m}d_jN^je_1$, we find that $A(H)=u_0^{1-m}d_0\in E$, hence $A(V)\subseteq E$ by linearity. Take $L=A$ and use \eqref{tangent}. The value at $H\otimes E_{12}$ determines $L(H)$.
\end{proof}

Put $V_+=\ker L$ and $\rho=b^{-1}\trd_{B/E}\Pi$. Fix $m>1$ and distinct $\alpha,\beta,\tau$. At $P^{(m)}$ append the $s$ coordinates of $Z_{\alpha\beta}$ to the $\mu$ minimal equations of $X_m$ of weight $(\alpha,\beta)$. Let $\D$ be the Jacobian of these $\mu+s$ equations in position $(\alpha,\beta)$. Then
$$
 \ker\D=V_+,\qquad \R=\ker\D^t\qquad\text{and}\qquad h=\dim\R=r+s-\rk L .
$$
Indeed, the old rows have kernel $V$ and $r$ independent relations. The trace rows restrict to $L$ on $V$. Thus projection onto their coefficients maps $\R$ onto $L(V)^\perp$ under the trace pairing of $E/K$, with kernel the old relations.

For $b_*\in\R$ denote by $M_{b_*}$ the ordered coefficient of the corresponding linear combination on $(\alpha,\tau),(\tau,\beta)$. To compute it in \eqref{centralexp}, choose a regular ambient lift of $g_m$. A change of lift adds multiples of the old equations to the trace equations. Subtracting the same multiples with their coefficients evaluated at $P^{(m)}$ identifies the two spaces of relations. The remaining difference lies in $\m_{\rm amb} I(X_m)$, where $\m_{\rm amb}$ is the ambient maximal ideal. Its mixed coefficient vanishes on pairs of tangent vectors to $X_m$. Hence $M_{b_*}|_{V_+\times V_+}$ is independent of the lift.

Relations among first variations also occur in \cite[\S\S5, 7--9]{OpenAI}. Here we separate the trace rows by \eqref{tracetest} over the field of a single block.

\begin{prop}\label{ranks}
Let $q>\max(1,h)$ be admissible. At a geometric generic point of $X_q$ denote the corresponding data by $r',h',\D',L',V'_+$. Then $r'\le r$, $h'=r'+sq-\rk L'\le\binom{h+1}{2}$ and
$$
 \rk(M_{b_*}|_{V'_+})\ge(q-h+1)(q-h)-2qh\qquad\text{for all }0\ne b_*\in\ker(\D')^t.
$$
\end{prop}
\begin{proof}
By Lemma~\ref{move}, $r'\le r$. Apply Lemma~\ref{ranktest} on $X_q$ at $S=\bigoplus_{i=1}^qP_i$ with independent generic $P_i$. In $S^{(m)}$ label the positions $i\alpha$ by block $i$ and repetition $\alpha$. Over a common splitting field the block polynomials are coprime, so $C_{\M_{nq}}(g_q(S))=\prod_i C_{\M_n}(g(P_i))$. Thus at outer weight $(\alpha,\beta)$ there are $sq$ trace rows and, by Lemma~\ref{weights}, $\mu q^2$ old rows.

On $(i\alpha,j\beta)$ with $i\ne j$ the trace rows vanish and the $\mu$ old rows are independent. Indeed, move $P_j$ from $P_i$ with general velocity $v\in V_0$. After linear elimination at the diagonal the $r$ remaining rows have independent linear terms $\pm\beta_k(-,v)$ by \eqref{mixedrow} and the proof of Lemma~\ref{scalar}. Write $K_{ij}$ for the common kernel of all $\mu$ rows. By the restriction argument following Lemma~\ref{weights}, $K_{ij}$ depends only on $P_i,P_j$. Within each block restriction identifies the old minimal equations and $g$ respects sums. Hence
$$
 \textstyle \ker\D(S)^t=\bigoplus_i\R_i,\qquad \dim\R_i=h\quad\text{and}\quad h_S=qh .
$$
If $h=0$, the rows are independent at $S$, hence also generically. Suppose $h>0$.

\step{The trace rows}
Fix $P_i=P$ and work over $K=\kappa(P_i)$ before splitting $E$. Use independent translation parameters $z_j=(t_j,X_j)$ for the other blocks at $P$. Choose the old equations by weights at the full diagonal. A regular ambient lift of $g_{qm}$ there may likewise be chosen by weights. Indeed, for a component of weight $\chi$ written $f/d$ with $d$ a unit, take $f_\chi/d_0$.

Let $\lambda_1,\ldots,\lambda_{h-r}$ be a $K$-basis of $L(V)^\perp\subseteq E$ for the trace pairing. Lift them to $\widetilde\lambda_l\in\R_i$ and complete to a basis by $r$ old relations. For regularity at the diagonal use the multiplier $\lambda_l E_{ii}$ and solve for $\mu-r$ old coefficients by a unit minor. Indeed, the first variations at $i$ involve only $\rho$ on this block. Interpolation in $g_q(S)$ could introduce denominators at the diagonal.

For $H_{ij}\in K_{ij}$ and $H_{ji}\in K_{ji}$ write $f_{ij}^\gamma\in\R_i^*$ for the mixed coefficient on
$$
 X=H_{ij}\ \text{in }(i\alpha,j\gamma)\qquad\text{and}\qquad
 Y=H_{ji}\ \text{in }(j\gamma,i\beta).
$$
Denote the first variations of the lift by $D_X,D_Y$, suppressing their positions. Write $S_j^{-1}g(P_j)S_j=g+\delta_j$ by Lemma~\ref{centraldecomp}, with $S_j(0)=1$. The translate of $\Phi$ has a unique root congruent to $g$ in the centralizer by successive approximation, so $\delta_j$ is the displacement of $g$ in $z_j$. Now
$$
 S_j^{-1}(g(P_j)Y-Yg)=(\ad g+L_{\delta_j})(S_j^{-1}Y).
$$
On $J$ the inverse is regular, and on $B$ it is left multiplication by $\delta_j^{-1}$. Thus $\St(D_Y)$ differs from $S_j\delta_j^{-1}\Pi(S_j^{-1}D_Y)$ by a regular term. The reverse product vanishes by weights since $i\alpha,j\gamma,i\beta$ are distinct even for $\gamma=\alpha$ or $\beta$. By \eqref{centralexp} and $B$-bilinearity of $\Pi$,
$$
 f_{ij}^\gamma(\widetilde\lambda_l)=A_{jl}-\Tr_{E/K}(\lambda_l N_j/\delta_j),
 \quad\text{where}\quad N_j=b^{-1}\trd_{B/E}(\Pi(D_X S_j)\Pi(S_j^{-1}D_Y)).       \eqn{pole}
$$
For regular mixed sections the $A_{jl}$ and the old columns are regular over $K$, and $N_j$ is regular over $E$ and independent of $l$.

\step{Independence}
Choose any $h$ distinct indices $j\ne i$ and any $\gamma_j$. We show that the $f_j=f_{ij}^{\gamma_j}$ are independent for general mixed entries. Renumber the chosen indices from $1$ to $h$ and put $d_0=h-r$. In the free coordinates $V$ let $M_j$ consist of the $r$ remaining old rows for the pair $P_i,P_j$.

For $j\le d_0$ we choose regular sections with $\delta_j\nmid N_j$. On $V_0\otimes_K E$ the linear part of $\delta_j$ is
$$
 V_0\otimes_K E\ \xrightarrow{\ L\otimes\id\ } E\otimes_K E
 \ \xrightarrow{\ \mathrm{mult}\ }\ E .
$$
Its kernel is a hyperplane. The exceptional locus in the proof of Lemma~\ref{scalar} has codimension $>1$. Thus the linear parts of $M_j$ on $W_0$ have rank $r$ at a general point of this hyperplane. Choose $r$ columns $C_0$ from a $K$-basis of $W_0$ so that $\Delta=\det(M_jC_0)$ has initial form $\Delta^*$ of degree $r$ nonzero there. Put
$$
 H_{ij}=\Delta w_0-C_0\operatorname{adj}(M_j C_0)M_jw_0,
 \qquad\text{so}\quad M_jH_{ij}=0 ,
$$
and restore the eliminated coordinates. Use the opposite rows similarly for $H_{ji}$, with minor $\Delta'$. For $r=0$ take $w_0$ both ways and $\Delta=\Delta'=1$. Since $L(C_0)=0$, the degree $r$ terms have $L$-values $u_0\Delta^*$ and $u_0(\Delta')^*$. As $S_j(0)=1$, Lemma~\ref{scalar} and \eqref{pole} yield
$$
 N_j^*=u_0^2\Delta^*(\Delta')^*,\qquad
 \deg N_j^*=2r\quad\text{and}\quad\delta_j^*\nmid N_j^* .
$$
In particular $N_j^*$ involves only $z_j$ and $\delta_j\nmid N_j$.

For $j>d_0$ choose separate arcs with velocities $v_j\in V_0$ such that $L(v_j)\ne0$ and $\beta(-,v_j)=(\beta_k(-,v_j))_k$ maps $W_0$ onto $K^r$. Both conditions hold on a nonempty open set and $K$ is infinite. Divide the rows in either direction by the arc parameter $t$. By \eqref{mixedrow}, $t^{-1}M_j\equiv\pm\beta(-,v_j)\bmod t$, so a maximal minor is a unit. Thus every pair in $U_j=W_0\cap\ker\beta(-,v_j)$ lifts to mixed sections along the arc.

Suppose $\det(f_j)=0$ and $d_0>0$. Expand along the first row, writing $c_l$ for the signed cofactors of its trace entries. Let $\mathbf y$ denote all other parameters and put $F_0=\Fr K[[\mathbf y]]$. By \eqref{pole} the $c_l$ are regular in $z_1$ over $F_0$, since the other denominators involve only $\mathbf y$. Extending $\Tr_{E/K}$ to $\Fr(F_0[[z_1]])$, we obtain
$$
 \textstyle \Tr(N_1(\sum_l\lambda_l c_l)/\delta_1)\in F_0[[z_1]],
 \qquad\text{so}\quad \delta_1\mid N_1\sum_l\lambda_l c_l
$$
by Lemma~\ref{tracelemma} with $K'=F_0$. Indeed, $E\otimes_K K[[\mathbf y]]=E[[\mathbf y]]$ since $[E:K]<\infty$, whence $E\otimes_K F_0=\Fr E[[\mathbf y]]$. Modulo $\delta_1$ the inclusion into the larger series ring is just
$$
 E[[X_1,\mathbf y]]\hookrightarrow(\Fr E[[\mathbf y]])[[X_1]] .
$$
Thus $\delta_1\nmid N_1$ still holds. Since $(\delta_1)$ is prime, the remaining factor vanishes at $z_1=0$, so $\sum_l\lambda_l c_l(0,\mathbf y)=0$. By independence over $F_0$ each $c_l(0,\mathbf y)=0$.

Delete this row and one trace column, keeping $z_1=0$. As $N_j^*$ involves only $z_j$, iteration leaves a vanishing determinant on the last $r$ rows and the old columns at $z_1=\cdots=z_{d_0}=0$. For $d_0=0$ this is the original determinant.

By \eqref{moments}, in a common basis the rows at the origins of the arcs are $(\beta_k(w,w'))_k$ with $w,w'\in U_j$. For $\lambda\ne0$,
$$
 \rk(\beta_\lambda|_{U_j})\ge R-2\operatorname{codim}_{V_0}U_j
 \ge R-2(s+r)>0 .
$$
Thus the possible values of each row span $K^r$. Choosing the rows successively independent contradicts vanishing, also for $r=0$ since the empty determinant is $1$.

On the irreducible open set of block tuples where the mixed rows have full rank, the $K_{ij}$ form vector bundles. Their direct sum is irreducible. In local bases the determinants are regular functions on this total space. For each determinant the preceding calculation exhibits a point over a field of fractions of formal series at which it is nonzero. Thus all these determinants are nonzero on a common dense open set. We now pass to a common splitting field.

\step{The rank estimate}
Put $v=\sum_{i<j}H_{ij}\otimes E_{ij}$. Restrict the old equations of $X_q$ at $S$ to the strictly upper positions. All variables have positive weight under $\diag(t^{q-1},\ldots,t,1)$, so only equations of weights $(i,j)$ with $i<j$ remain. Their Jacobian at $S$ is onto by the mixed row calculation. Hence $v$ lifts to an arc and lies on the tangent cone.

For $b_*=(b_i)\in L_v$ apply $b_*^t(\dd\D)_S(v)$ to $Y=H_{ji}$ in $(j\alpha,i\beta)$. We claim that
$$
 f_{ij}^{\alpha}(b_i)+f_{ji}^{\beta}(b_j)=0\qquad\text{for }i<j. \eqn{link}
$$
For the old equations this is the mixed coefficient. For the trace rows put $A=g_q(S)$, $T=v^{(m)}$ and let $D_{T,Y}$ be the mixed variation of the lift. By coprimality and the monic relation, $1,A,\ldots,A^{sq-1}$ remain a basis of the algebra generated by $A$ near $S$. Thus $\lambda$ extends regularly as a polynomial in $A$, and $\Pi,\St$ are regular by constant rank. Since $\trd_{D/K}|_B=\Tr_{E/K}\circ\trd_{B/E}$ and the centralizer is orthogonal to the image of $\ad A$, the row on $Y$ is $b^{-1}\trd(\lambda(D_Y)_{\alpha\beta})$.

By repetition $\dot A^{(m)}=D_T$. Suppressing repetitions, differentiate $[\lambda,A]=0$. Then
$$
 [A,\dot\lambda]=[\lambda,D_T]=[A,[\lambda,\St(D_T)]] .
$$
Thus $\dot\lambda-[\lambda,\St(D_T)]$ centralizes $A$ and pairs to zero with the off-diagonal $D_Y$. The derivative of the row is
$$
 b^{-1}\trd(\lambda(D_{T,Y}-D_T\St(D_Y)-D_Y\St(D_T))_{\alpha\beta}).
$$
Indeed in the trace of $[\lambda,\St(D_T)]D_Y$ move $\St$ in the first term by $\St^*=-\St$ and use $\St(D_Y\lambda)=\St(D_Y)\lambda$. By \eqref{centralexp} these are precisely the mixed terms through $j\alpha$ and $i\beta$, the only paths allowed by weights. This proves \eqref{link}.

Take $I\subseteq\{1,\ldots,q\}$ with $|I|=h$. By \eqref{link}, $b_i=0$ for $i\in I$ forces $h$ independent forms to vanish on each remaining $b_j$. Thus $L_v\to\bigoplus_{i\in I}\R_i$ is injective. The $\binom h2$ relations within $I$ are independent since the $h-1$ forms at each $i\in I$ are independent. Hence
$$
 h'\le\dim L_v\le h^2-\tbinom h2=\tbinom{h+1}2 .
$$
For $0\ne b_*\in L_v$ and $\tau\notin\{\alpha,\beta\}$,
$$
 \#\{i\mid b_i\ne0\}\ge q-h+1
 \quad\text{and}\quad
 \#\{j\ne i\mid f_{ij}^{\tau}(b_i)\ne0\}\ge q-h\quad\text{whenever }b_i\ne0.
$$
By weights $K_{ij}$ pairs only with $K_{ji}$. After a column permutation these ordered pairs contribute distinct nonzero diagonal blocks. Thus $\rk(M_{b_*}(S)|_{\ker\D(S)})\ge(q-h+1)(q-h)$. By \eqref{test} the rank drops by at most $2(qh-h')\le 2qh$.
\end{proof}

\section{Varying the coefficients}\label{sec:vary}

Use subscripts $0$ for the data of \S\ref{sec:forms} at a retained degree $n_0$. Put $H_0=\binom{h_0+1}{2}$ and choose an admissible $q_0>\max(1,h_0)$ so large that $n=q_0n_0\ge N_0$ and
$$
 (q_0-h_0+1)(q_0-h_0)-2q_0h_0\ge4H_0^2+2H_0+2r_0 .
$$
Apply Lemma~\ref{twist} to the original $X$ with the total multiplier as in \S\ref{sec:root}. After a common splitting the ranks are those of Proposition~\ref{ranks}. Use $P,K,D,V_0,V,r,s,h$ for the data at this new degree. Then
$$
 s=q_0s_0,\qquad r\le r_0,\qquad h=r+s-\rk L\le H_0
 \quad\text{and}\quad \rk(M_{b_*}|_{V_+})\ge4H_0^2+2H_0+2r_0
$$
for $0\ne b_*\in\R$. We retain \eqref{initialbounds}. In particular, for $W_0=\ker(L|_{V_0})=V_0\cap V_+$ we have
$$
 \operatorname{codim}_{V_+} W_0\le r-u\quad\text{and}\quad
 \rk(M_{b_*}|_{W_0})\ge4h^2+2h . \eqn{rankB}
$$

At $P^{(m)}$ write $\mathcal O$ for the completion as in \eqref{centralexp} and put $Z_0=\pi_m Z$. Let $\mathfrak a\subset \mathcal O$ be the ideal of the entries of all $s$ coordinates of $Z_0$ in a $K$-basis of $E$. Write $Y_m$ for the germ defined by $\mathfrak a$.

\begin{lemma}\label{projected}
The tangent space and dimension of $Y_m$ at $P^{(m)}$ are
$$
 T_{P^{(m)}}Y_m=V_0\otimes I_m\oplus V_+\otimes\slm_m
 \qquad\text{and}\qquad \dim Y_m=(c-s)m^2+u+s . \eqn{dimY}
$$
Its cone satisfies the conditions of \S\ref{sec:equations} with $h$ forms and subspace $W_0$.
\end{lemma}
\begin{proof}
For $m=1$, $Y_1=X_1$ locally. For $m>1$ the tangent space follows from Lemma~\ref{scalar}. Linear elimination leaves $(r+s-\rk L)(m^2-1)=h(m^2-1)$ equations. Their quadrics vanish on $V_0\otimes I_m$ by repetition of the smooth block.

Take $H\in V_+$, $C\in\slm_m(\kappa)$ and $\partial\in\operatorname{Der}_\kappa K$. Over $K[\epsilon,t]/(\epsilon^2,t^2)$ put $A=P^{(m)}+tH\otimes C$. Since $\dd W(H\otimes C)=0$, we have $\Phi(g_m(A))=0$. Applying $1+\epsilon\partial$ to $A$ and this identity, we obtain
$$
 A'=A+\epsilon\,\partial P\otimes I_m+\epsilon t\,\partial H\otimes C\in X_m
 \quad\text{and}\quad
 (\Phi+\epsilon\partial\Phi)(g_m(A'))=0 ,
$$
as $X_m,g_m$ are defined over $\kappa$. Thus $Z_0(A')=0$ by Lemma~\ref{powers}. After elimination the remaining equations have no linear terms, so $\epsilon t\,\partial H\otimes C$ makes no contribution. As $\partial P$ ranges over $V_0$, all mixed terms vanish.

By \S\ref{sec:equations} each quadric of weight $(1,2)$ is determined by its coefficient on $(1,3),(3,2)$. These are precisely the ordered forms $M_{b_*}|_{V_+}$ of \S\ref{sec:forms}. In view of \eqref{rankB}, any basis of $\R$ determines $h$ independent forms. Conjugation spans the corresponding traceless matrix equations, accounting for all $h(m^2-1)$ quadrics. Repetition from $m$ to $mb'$ restricts the old minimal rows onto those at $m$ and commutes with \eqref{centralexp} by uniqueness. Thus the spaces of ordered forms agree, as in Lemma~\ref{move}.

Take $m=a^2$, $J_0=\diag(I_a,0)$ and $N=E_{a+1,a+2}$. For $w\in W_0$, $H\in V_+$ put
$$
 A''=P^{(m)}+\epsilon w\otimes J_0+tH\otimes N .
$$
The two directions occupy separate blocks of size $a$, on each of which $\Phi$ annihilates the value of $g_a$. The sum identity of Lemma~\ref{choose} holds as an identity of regular maps, hence also over $K[\epsilon,t]/(\epsilon^2,t^2)$. Thus $\Phi(g_m(A''))=0$ and $A''\in Y_m$ by Lemma~\ref{powers}. Comparing coefficients of $\epsilon t$ with $\pi_m(J_0)N=N\pi_m(J_0)=-N/a$, we get
$$
 M_{b_*}(w,H)+M_{b_*}(H,w)=0 .
$$
Now \eqref{rankB}, Lemma~\ref{cone} and the initial form argument of \S\ref{sec:equations} prove the cone assertion. As $\dim V_+-h=c-s$ and $\dim V_0=c+u$, we obtain \eqref{dimY}.
\end{proof}

The ideal $(Z_0)$ of the entries of the single traceless matrix over $\mathcal O_E$ is contained in $\mathfrak a \mathcal O_E$. We first work modulo this smaller ideal.

\begin{lemma}\label{recover}
In $\M_m(B)\otimes_E \mathcal O_E$ we have
$$
 W\equiv m^{-1}\Tr(Z)I_m\pmod{(Z_0)} .
$$
\end{lemma}
\begin{proof}
For $m=1$ use Lemma~\ref{powers} with $\Phi_1$. Suppose $m>1$ and put $S=\mathcal O_E/(Z_0)$. On $V\otimes\slm_m$ the differential of $Z_0$ over $E$ is $\lambda\otimes\id$, where
$$
 \lambda:V\otimes_K E\xrightarrow{\,L\otimes\id\,}E\otimes_K E
 \xrightarrow{\ \mathrm{mult}\ }E\qquad\text{and}\qquad
 \lambda(w_0\otimes1)=u_0\ne0 .
$$
Thus after linear elimination the $m^2-1$ entries of $Z_0$ other than its last diagonal entry serve as ambient parameters. On $(V_0\otimes_K E)\cap\ker\lambda$ the old forms have rank at least $R-2$ for nonzero combinations. By \eqref{initialbounds} and Lemma~\ref{cone} the restricted quadrics form a regular sequence and $\gr S$ is a domain.

Put $N=W-m^{-1}\Tr(Z)I_m$. Its linear part is that of $1\otimes Z_0$ by Lemma~\ref{scalar}. Suppose the image of $N$ in $S$ has order $j\ge2$ and initial matrix $D_0\ne0$. Assign weight $j$ to the free entries of $Z_0$ and weight one to the remaining parameters. For each old equation $f$ after elimination its weighted initial form is $f^*|_{Z_0=0}$. Thus $\gr_{\rm wt}\mathcal O_E=(\gr S)[Z_0]$ by \S\ref{sec:equations}. Since $N\in\m^j+(Z_0)$ entrywise, it follows on comparing linear terms that
$$
 N-1\otimes Z_0\in\m^j+\m(Z_0)
 \quad\text{and}\quad \operatorname{in}_j N=D_0+1\otimes Z_0 ,
$$
where $\m$ denotes the maximal ideal of $\mathcal O_E$.

Put $F_*=\Fr(\gr S)$. Scalar translation preserves \eqref{powerbound}. Taking the part of weight $jm(m+1)/2$ for $N$, we obtain over $F_*[Z_0]$
$$
 1\wedge A\wedge\cdots\wedge A^m=0,\qquad\text{where}\quad A=D_0+1\otimes Z_0 .
$$
For $J=\sum_{i<m}E_{i+1,i}$ and $U\in\GL_m(E)$ substitute $Z_0=t^{-1}UJU^{-1}$. Conjugate by $U^{-1}$ and clear powers of $t$. Then
$$
 1\wedge(J+tD')\wedge\cdots\wedge(J+tD')^m=0,\qquad\text{where}\quad D'=U^{-1}D_0U .
$$
Since $1,J,\ldots,J^{m-1}$ are independent and $J^m=0$, we deduce from the linear term that
$$
 \textstyle \sum_{i=0}^{m-1}J^iD'J^{m-1-i}\in\langle 1,J,\ldots,J^{m-1}\rangle_{F_*}.
$$
Write $C$ for this sum and $\rho$ for the normalized partial reduced trace. Since $\rho(N)=Z_0$, we have $\rho(D_0)=\rho(D')=0$. Thus $C=\rho(C)=0$. In particular,
$$
 \textstyle D'_{1m}=C_{11}=0\qquad\text{and}\qquad \sum_iD'_{ii}=C_{m1}=0 .
$$
Replacing $U$ by $UP$ for permutation matrices $P$ shows that $U^{-1}D_0U$ is diagonal for every $U$. Taking $U=I+E_{ij}$ now forces $D_0=d_0 I_m$ with $md_0=0$, contrary to $D_0\ne0$.
\end{proof}

\step{The coefficient maps}
At $P^{(m)}$ the columns $1,g_m,\ldots,g_m^{s-1}$ have a unit minor of order $s$. Use its rows to solve for $\theta_m=(a_0,\ldots,a_{s-1})$ in
$$
 \textstyle f_m(g_m)=0,\qquad\text{where}\quad f_m(T)=T^s+\sum_{i=0}^{s-1}a_iT^i .
$$
The $a_i$ are regular near the repetition. Let $\mathfrak b$ be the ideal of all entries of $f_m(g_m)$ in the local ring before completion. We claim that $\mathfrak b\mathcal O=\mathfrak a$.

Indeed, modulo $\mathfrak a\mathcal O_E$ the element $g+W$ belongs to the scalar copy of $\mathcal O_E/\mathfrak a\mathcal O_E$ by Lemma~\ref{recover}. This algebra is free of rank $s$ over $\mathcal O/\mathfrak a$. The characteristic polynomial of multiplication by that scalar annihilates $g_m$ modulo $\mathfrak a$. By the unit minor it coincides with $f_m$, so $\mathfrak b\mathcal O\subseteq\mathfrak a$. Over $\mathcal O/\mathfrak b\mathcal O$, $f_m$ is a monic deformation of $\Phi$ annihilating $g_m$. Lemma~\ref{powers} implies $Z_0=0$ there, proving the reverse inclusion.

By faithful flatness of completion these equations define the algebraic germ $Y_m$. Repetition and conjugation preserve $\theta_m$ by uniqueness. If $A_j\in Y_q$ with $\theta_q(A_j)=\theta$ for $1\le j\le m$, the same polynomial annihilates all $g_q(A_j)$. Thus locally
$$
 A_1\oplus\cdots\oplus A_m\in Y_{qm}
 \quad\text{and}\quad \theta_{qm}(A_1\oplus\cdots\oplus A_m)=\theta . \eqn{equalsum}
$$
By Lemma~\ref{choose} the sum identity for $g$ holds on the product of the old varieties wherever both sides are regular. Restricting it to the subscheme defined by equality of the coefficients proves \eqref{equalsum} also over rings with nilpotents. These open sets contain the repeated point, hence also the repetition of the generic point of $Y_q$.

Pass to $K^{\perf}$. This extension is purely inseparable, so $[EK^{\perf}:K^{\perf}]=s$ by separability, and $D$ remains division as in Lemma~\ref{twist}. By Lemma~\ref{projected} the tangent cone at $P^{(m)}$ is geometrically integral. Thus a unique geometric component passes through this rational point. It is Galois invariant and hence descends to the perfect field $K^{\perf}$. Denote its closure in the unit group by $Y_m$. By \eqref{dimY} the spaces in \eqref{tangent} are now $V_0,V_+$, respectively, and in Lemma~\ref{move} we take
$$
 c_Y=c-s,\qquad u_Y=u+s,\qquad r_Y=h\qquad\text{and}\qquad B_Y=W_0 .
$$
The ordered coefficients recover the space of forms over the base field as in \S\ref{sec:equations}. For the division form of $Y_q$ in Lemma~\ref{twist} use two fresh independent parameters. Fix an algebraically closed field $\kk$ containing the new constants before choosing the generic point of $Y_q$.

\section{Fixing the coefficients}\label{sec:fixed}

\begin{proof}[Conclusion of the proof of Proposition~\ref{ind}]
By \eqref{equalsum} repetition induces $\kk[\theta_{qm}]\twoheadrightarrow\kk[\theta_q]$. Thus
$$
 \td_\kk\kk(\theta_q)\le\td_\kk\kk(\theta_{qm})\le s .
$$
For $q$ large these dimensions agree, so the surjections are isomorphisms. Choose entries $t_1,\ldots,t_{h_\theta}$ forming a common transcendence basis.

Let $P'$ be generic on $Y_q$ over $\kk$ and put $\kk'=\overline{\kk(P')}$. Near $(P')^{(m)}$ over $\kk'$ we have
$$
 V_m=(\theta_{qm}^{-1}(\theta_q(P')))_{\red}
 =\{Z\in Y_{qm}\mid t_i(Z)=t_i(P')\text{ for all }1\le i\le h_\theta\}_{\red}.
$$
Indeed, each remaining coefficient $\tau$ is algebraic over $\kk(t_1,\ldots,t_{h_\theta})$. Its equation specializes to a nonzero polynomial by genericity. In the local ring every factor $\tau-\lambda$ with $\lambda\ne\tau(P')$ is a unit.

\step{Scalar directions}
Apply Lemma~\ref{move} to $Y$. Write $V'_0=T_{P'}Y_q$, $V'$ for the other tangent summand, $\beta'_1,\ldots,\beta'_{r'}$ for the forms and $B'=T_{P'}V_1$. By the height theorem and \eqref{dimY},
$$
 \dim B'\ge(c-s)q^2+u+s-h_\theta,\qquad
 \dim V'=(c-s)q^2+r'\quad\text{and}\quad r'\le h .
$$
For $v\in B'$, $H\in V'$ take $m=a^2$, $J_0=\diag(I_a,0)$ and $N=E_{a+1,a+2}$. Over $\kk'[\epsilon,z]/(\epsilon^2,z^2)$,
$$
 (P')^{(m)}+\epsilon v\otimes J_0+zH\otimes N\in Y_{qm}.
$$
For the first $a$ blocks repeat the point $P'+\epsilon v$ of $V_1$. In the next group $\dd\theta_{qa}$ vanishes on $H\otimes E_{12}$ by diagonal conjugation. Thus all groups have the same coefficients and \eqref{equalsum} applies.

As $\pi_m(J_0)\ne0$, the tangent decomposition implies $B'\subseteq V'$. Since $\pi_m(J_0)N=N\pi_m(J_0)=-N/a$, the same comparison of mixed terms as in Lemma~\ref{projected} shows that
$$
 \beta'_i(v,H)=-\beta'_i(H,v)\qquad\text{and}\qquad
 \operatorname{codim}_{V'} B'\le r'-u-s+h_\theta\le r'.
$$
For $h>0$ let $R_Y\ge4h^2+2h$ be the bound in \eqref{rankB}. By \eqref{growth}, for $\lambda\ne0$ and $q$ sufficiently large,
$$
 \rk(\beta'_\lambda|_{B'})\ge q^2R_Y-2(hq^2-r')-2r'
 =q^2(R_Y-2h)\ge4(r')^2+2r'.
$$
If $h=0$ there are no forms. Thus by Lemma~\ref{cone} and \S\ref{sec:equations} the tangent cone of $Y_{qm}$ at $(P')^{(m)}$ is the product of $V'_0\otimes I_m$ and the cone of the $\beta'_i$ on $V'\otimes\slm_m$. The bound on $q$ is independent of $m$.

\step{The reduced fibers}
For $0\le j\le h_\theta$ let $S_j$ be the local ring at $(P')^{(m)}$ of the reduced fiber of the first $j$ entries over $\kk'$. Put
$$
 k_j=\kk(t_1,\ldots,t_j)^{\perf}\qquad\text{and}\qquad L_{q,j}=\kk(Y_q)k_j .
$$
We show by induction on $j$ that for all large $q$ and every $m$, $S_j$ is a normal domain and its cone is obtained from the preceding product by deleting $j$ scalar variables. The case $j=0$ follows from \S\ref{sec:equations}.

Suppose this holds for $j<h_\theta$. Let $O$ be the local ring of $Y_{qm}$ over $\kk$ at the generic repetition of $Y_q$. Its residue field is $\kk(Y_q)$ by projection onto the first block. Since the residues of $t_1,\ldots,t_j$ are independent, $\kk(t_1,\ldots,t_j)\subseteq O$. By pure inseparability
$$
 O_j=(O\otimes_{\kk(t_1,\ldots,t_j)} k_j)_{\red}
$$
is a local domain with fraction field $L_{qm,j}$ and residue field $L_{q,j}$. Use the embedding $k_j\to\kk'$ induced by $P'$. Since $k_j$ is perfect, $O_j\otimes_{k_j}\kk'$ is reduced. Its localization at $(P')^{(m)}$ is $S_j$, since tensoring before reduction imposes $t_i=t_i(P')$ for $i\le j$. The flat local map $O_j\to S_j$ is faithfully flat, whence
$$
 bS_j\cap O_j=bO_j\quad\text{for every }b\in O_j\qquad\text{and}\qquad
 S_j\cap\Fr O_j=O_j .
$$
Thus $O_j$ is normal.

Write $t_{j+1}=w_q^{e_q}$ in $L_{q,j}$ with $e_q$ the largest possible power of $p$, or $1$ in characteristic zero. Transcendence over $k_j$ bounds $e_q$ as in \S\ref{sec:root}. By normality $w_{qm}\in O_j$. Reducing in $L_{q,j}$, we have
$$
 \bar w_{qm}^{\,e_{qm}}=t_{j+1}=w_q^{e_q},\qquad\text{so}\quad e_{qm}\le e_q .
$$
Hence for all large $q$, $e_{qm}=e_q$ and $\bar w_{qm}=w_q$. We have $\dd w_q\ne0$ over $k_j$ by maximality and perfection if $p>0$, and by transcendence if $p=0$. In $S_j$ put
$$
 w=w_{qm}-w_q(P'),\qquad\text{so}\quad w^{e_q}=t_{j+1}-t_{j+1}(P').
$$
The linear part $w^*$ is nonzero on scalar directions by repetition, since for $m=1$ the cotangent space is $\Omega^1_{L_{q,j}/k_j}\otimes_{L_{q,j}}\kk'$. It vanishes on $V'\otimes\slm_m$ by conjugation invariance and trace duality, as $w_{qm}$ is the unique such root. Thus $w^*$ is regular in $\gr S_j$ and
$$
 \gr(S_j/(w))=(\gr S_j)/(w^*)
$$
deletes one scalar variable. Since $w^*$ is regular, so is $w$. Starting with the complete intersection $S_0$, we have thus factored out a regular sequence. The remaining initial equations are the same quadrics in the traceless variables. Hence $S_j/(w)$ is a normal domain by the argument of \S\ref{sec:equations}. Thus $\sqrt{(w^{e_q})}=(w)$ and $S_{j+1}=S_j/(w)$, as required.

\step{The new family}
Fix $q>1$ large enough for the rank estimate and these finitely many steps. Then $V_1$ is smooth at $P'$ of dimension $\dim Y_q-h_\theta$. By repetition and equality of dimensions,
$$
 T_{(P')^{(m)}}V_m=B'\otimes I_m\oplus V'\otimes\slm_m
 \quad\text{and}\quad \dim_{(P')^{(m)}}V_m=(c-s)q^2m^2+u+s-h_\theta .
$$
Realize $P'=P_+$ in the division algebra $A_+$ of degree $n_+=nq$ over the countable perfect field $k_+$ of Lemma~\ref{twist}, using the same twist at all sizes $qm$. The tensor embeddings induce $A\otimes_k k_+\hookrightarrow A_+$. Thus $k(x)\otimes_k k_+$ is a field and $\Irr_{k_+}(x_+)=T^d-\alpha$.

Let $X_m^+$ be the closure in the unit group of the component of $V_m$ through $(P')^{(m)}$. The geometric germ is integral, so the component is unique and descends to $k_+$. Conjugation and direct sums preserve the germs by \eqref{equalsum}, hence the components by irreducibility. The old equations persist.

\step{The new relation}
By the unit minor of \S\ref{sec:vary} the fixed polynomial is minimal for $g'=g_q(P')$ over $k_+$. If $g'$ were algebraic over $\kappa$, its equation would specialize at $P^{(q)}$ to one for $g$, a contradiction. Thus $\kappa(g)\simeq\kappa(g')$ and $\Gamma(T,g')$ is separable by Lemma~\ref{choose}. Over $k_+[g']$ write
$$
 \Gamma(T,g')=I(T)J(T),\qquad
 I=\Irr_{k_+[g']}(G_q(P'))\quad\text{and}\quad
 h_+=\Irr_{k_+}(F_q(P')) .
$$
On the new germs $g'\mapsto g_{qm}$ defines a homomorphism of $k_+[g']$ into the centralizer of $G_{qm}$ since $g_{qm}$ satisfies the fixed polynomial and commutes with $G_{qm}$. As $(I,J)=1$, $J(G_{qm})$ is a unit at the repetition. Hence
$$
 0=\Gamma(G_{qm},g_{qm})=I(G_{qm})J(G_{qm})
 \qquad\text{implies}\qquad I(G_{qm})=0 .
$$
Since $I(T)\mid h_+(T^Q)$, we have $h_+(F_{qm})=0$ on each $X_m^+$.

This verifies Definition~\ref{data}, with
$$
 u_+=u+s-h_\theta\ge u\qquad\text{and}\qquad
 \gamma_+=\tfrac{(c-s)q^2}{(nq)^2}=\gamma-\tfrac{s}{n^2}\ge\gamma-\tfrac1n .
$$
Since $n\ge N_0$, we may take $N=n$.
\end{proof}

\section{Construction of the algebraic division ring}\label{sec:construction}

We identify sequences which agree for all sufficiently large indices. As in \cite[\S3.3]{OpenAI}, we use a finite multiplication table.

\begin{lemma}\label{finite}
For $i\ge0$ let $B_i$ be a finite-dimensional central division algebra over $F$. Put
$$
 \textstyle \mathcal P=(\prod_{i\ge0}B_i)\,/\,(\bigoplus_{i\ge0}B_i),
$$
with $F$ embedded diagonally. If $C$ is a division $F$-subalgebra of $\mathcal P$ with $[C:F]<\infty$, then for all sufficiently large $i$
$$
 C\hookrightarrow B_i\quad\text{over }F\qquad\text{and}\qquad [Z(C):F]\deg C\mid\deg B_i ,
$$
where $(\deg C)^2=[C:Z(C)]$. For finitely many $c\in C$ with prescribed representatives $(c_i)$, the embeddings may be chosen to send $c$ to $c_i$.
\end{lemma}

\begin{proof}
Choose a unital $F$-linear lift $\sigma=(\sigma_i)\colon C\to\prod_i B_i$ of the inclusion $C\subseteq\mathcal P$. For an $F$-basis $b_1,\ldots,b_s$ of $C$ the identities
$$
 \sigma_i(b_jb_k)=\sigma_i(b_j)\sigma_i(b_k)\qquad\text{and}\qquad \sigma_i(c)=c_i
$$
hold for all large $i$, simultaneously for all $j,k$ and all prescribed $c$. Thus $\sigma_i$ is a unital $F$-algebra map, hence injective. Extend a maximal subfield $L$ of $C$ to a maximal subfield $N$ of $B_i$. By the degree formula for maximal subfields in \cite[(15.8)]{Lam}, $[Z(C):F]\deg C=[L:F]\mid[N:F]=\deg B_i$.
\end{proof}

\begin{proof}[Proof of Theorem~\ref{thD}]
Let $k'$ be the algebraic closure of the prime field of characteristic $p$ and $\alpha,\beta$ independent indeterminates over $k'$. Put $k_0=k'(\alpha,\beta)^{\rm perf}$. For a primitive $d$th root of unity $\omega\in k'$ take the symbol algebra
$$
 A_0=k_0[x_0,v],\qquad x_0^d=\alpha,\quad v^d=\beta\quad\text{and}\quad x_0v=\omega vx_0 .
$$
By the Laurent series argument of Lemma~\ref{twist}, $A_0$ is division. The symbol basis shows that $\operatorname{Irr}_{k_0}(x_0)=T^d-\alpha$. For $g_0=P=1$, $y_0=x_0$ and $X_m=U_m$ we have $V_0=V=A_0$, $r=u=0$ and $\gamma=1$.

Put $\delta=1-2/d>0$. For each $k_j=Z(A_j)$ list $k_j\langle X,Y\rangle=\{f_{jt}\mid t\ge0\}$. Order the pairs $(j,t)$ by increasing $j+t$, breaking ties arbitrarily. For a similar enumeration, see \cite[\S3.1]{OpenAI}. At the $i$th pair, $i\ge1$, we have $j<i$, so $f_{jt}\in k_{i-1}\langle X,Y\rangle$. Use the construction in the proof of Proposition~\ref{ind} for $A_{i-1}$ and $f_{jt}$, with $N_0>2^{i+1}/\delta$. Write $A_i$ for the resulting algebra, $g_i=P_+$, $x_i$ for the image of $x_0$ and $y_i=g_ix_ig_i^{-1}$. Then
$$
 \textstyle M_i=\deg A_i=d\ell^{a_i},\qquad 0=a_0<a_1<\cdots
 \quad\text{and}\quad
 \gamma_i\ge1-\sum_{j=1}^i N_j^{-1}>1-\delta/2 ,
$$
where $N_j$ is the integer $N$ at step $j$.

\step{Generation}
Fix $i\ge1$ and omit subscripts. We claim that $B=k[x,gxg^{-1}]=A$. Compute transcendence degrees over the algebraically closed field of constants $\kk$ used to split the algebra before adjoining $g$, so $x\in\M_M(\kk)$. In the nonconstant case of \S\ref{sec:root} we have $M=nq$ and $\gamma=(c-s)/n^2$ at the new stage. As $g$ is generic on $Y_q$, \eqref{dimY} implies that $\td_\kk(g)=(c-s)q^2+u+s$. In the constant case $g$ is generic on $X_m$, so $\td_\kk(g)=cm^2+u$ with $M=nm$ and $\gamma=c/n^2$. In either case
$$
 \td_\kk(g)\ge\gamma M^2>(1-\delta/2)M^2 .
$$

Suppose $B\ne A$. As $B$ is a finite-dimensional domain over $k$, it is a division ring. By the double centralizer theorem in \cite[(15.4)]{Lam}, we may choose $z\in C_A(B)\setminus k$. Put $e=[k(z):k]\ge2$. Over an algebraic closure of $k$ containing $\kk$ consider the eigenspaces $W_i$ of $x$ and $U_j$ of $z$. Since $k$ is perfect and the reduced characteristic polynomials are powers of the minimal polynomials, $\dim W_i=t=M/d$ and $\dim U_j=M/e$. As $z,g^{-1}zg\in C_A(x)$,
$$
 \textstyle W_i=\bigoplus_j(W_i\cap U_j)=\bigoplus_j(W_i\cap g^{-1}U_j).
$$
In either decomposition a summand of dimension $t_j$ has a basis matrix with $t_j$ rows forming $I_{t_j}$. Hence at most
$$
 \textstyle \sum_j t_j(t-t_j)=t^2-\sum_j t_j^2\le(1-1/e)t^2
$$
parameters suffice per decomposition. The $2d$ decompositions determine $U_j,g^{-1}U_j$. Counting also the isomorphisms $g:g^{-1}U_j\to U_j$, we obtain
$$
 \td_\kk(g)\le 2d(1-1/e)t^2+e(M/e)^2
   =(2/d+\delta/e)M^2\le(1-\delta/2)M^2 ,
$$
a contradiction.

\step{Passage to $D$}
For $i\ge1$ no $k_{i+1}$-algebra embedding $A_i\otimes_{k_i}k_{i+1}\hookrightarrow A_{i+1}$ can carry $(x_i,y_i)$ to $(x_{i+1},y_{i+1})$, since it would be onto and $M_i<M_{i+1}$. We therefore pass to the quotient of Lemma~\ref{finite}. Compare the treatment of the center via an ultraproduct in \cite[\S\S3.2--3.3]{OpenAI}.

Put $F=\bigcup_i k_i$ and $B_i=A_i\otimes_{k_i}F$. By Proposition~\ref{ind}, $A_i\otimes_{k_i}k_j\hookrightarrow A_j$ for $j\ge i$. Hence $B_i=\bigcup_{j\ge i}(A_i\otimes_{k_i}k_j)$ is a central division algebra over $F$ of degree $M_i$. For $a\in A_i$, $k_i(a)\otimes_{k_i}F$ is a field, so $\operatorname{Irr}_{k_i}(a)$ remains irreducible over $F$.

In $\mathcal P$ let $x,y$ be the classes of $(x_i),(y_i)$ and put $D=F[x,y]$. For $z=f(x,y)\in D$ the polynomial $f$ occurs in some row. If $h_f$ is the minimal polynomial fixed at the corresponding step $j$, then $h_f(f(x_i,y_i))=0$ for $i\ge j$. Thus $h_f(z)=0$. By irreducibility and the degree formula for maximal subfields of $A_j$ given in \cite[(15.8)]{Lam},
$$
 F[z]\simeq F[T]/(h_f)\qquad\text{and}\qquad [F[z]:F]=\deg h_f\mid M_j .
$$
Thus each $F[z]$ is a field and $D$ is a division ring. Put $z_i=f(x_i,y_i)$. If $z\in Z(D)$, then for all large $i$,
$$
 [z_i,x_i]=[z_i,y_i]=0,\qquad\text{so}\qquad z_i\in Z(F[x_i,y_i])=Z(B_i)=F .
$$
Hence $h_f$ has a root in $F$. By irreducibility $\deg h_f=1$ and $z\in F$.

If $[D:F]<\infty$, then by Lemma~\ref{finite} there are embeddings $\sigma_i:D\hookrightarrow B_i$ with $\sigma_i(x)=x_i$, $\sigma_i(y)=y_i$ for all large $i$. But $\sigma_i(D)=F[x_i,y_i]=B_i$, contrary to $[B_i:F]=M_i^2\to\infty$.

Both $D$ and its center $F$ are countable, and $F$ is perfect and contains all roots of unity. The minimal polynomial $T^d-\alpha$ of $x_0$ remains irreducible over $F$. Both $x$ and $y$ are roots, so they are conjugate by Dickson's theorem in \cite[(16.8)]{Lam}.

\Needspace{12\baselineskip}
\step{The center when $d$ is a power of $\ell$}
Suppose $d$ is a power of $\ell$. In row $i$ list also the monic polynomials in $k_i[T]$, one alongside each entry. Before applying Proposition~\ref{ind}, take the splitting field $E$ of the accompanying polynomial over the current center $k$. As in Draxl \cite[\S17, p.~120]{Draxl}, choose a Sylow $\ell$-subgroup $S$ of $\operatorname{Gal}(E/k)$ and extend scalars to $E^S$. Since $\ell\nmid[E^S:k]$ and $\deg A$ is a power of $\ell$, it follows from \cite[\S9, Corollary~8]{Draxl} that $A$ remains a division algebra. The geometric hypotheses of Definition~\ref{data} persist.

Each monic irreducible $h\in F[T]$ occurs in some row. Embed the corresponding $E$ in $\overline F$ over $E^S$. Then $EF$ is the splitting field of $h$ over $F$, and restriction embeds $\operatorname{Gal}(EF/F)$ in $S$. Hence $\deg h\mid[EF:F]\mid |S|$. As $F$ is perfect, the primitive element theorem in \cite[Tag 030N]{Stacks} completes the proof.
\end{proof}

Since $D$ is a division ring, the projection of $\mathcal P$ onto any nonprincipal ultraproduct of the $B_i$ is injective on $D$. For each finite-dimensional division $F$-subalgebra $C$ of $D$, it follows from Lemma~\ref{finite} that
$$
 C\hookrightarrow B_i\quad\text{over }F\qquad\text{and}\qquad [Z(C):F]\deg C\mid d\ell^{a_i}\quad\text{for all large }i .
$$

For a positive integer $m$ let $m_{\ell'}$ be its largest divisor prime to $\ell$.

\begin{corollary}\label{cor:spectrum}
For the division ring of Theorem~\ref{thD},
$$
 \{[F(z):F]_{\ell'}\mid z\in D\}=\{t\in\mathbb Z_{>0}\mid t\text{ divides }d_{\ell'}\}.
$$
\end{corollary}

\begin{proof}
One inclusion follows from Theorem~\ref{thD}. For a positive divisor $t$ of $d_{\ell'}$ put $z=x^{d/t}$. Then $z^t=\alpha$ and $[F(x):F(z)]\le d/t$. Since $[F(x):F]=d$, we have $[F(z):F]=t$.
\end{proof}

\begin{prop}\label{prop:quadratic}
Let $D=F[x,y]$ be a division ring with center $F$. If $x,y$ satisfy a common monic quadratic over $F$, then $[D:F]\le4$.
\end{prop}

\begin{proof}
Write $x^2=cx-b$ and $y^2=cy-b$ with $b,c\in F$. For $h=xy+yx-c(x+y)$ we have $[x,h]=[x^2-cx,y]=0$ and similarly $[y,h]=0$. Hence $h\in F$. Since $yx=h+c(x+y)-xy$, the space $F+Fx+Fy+Fxy$ is stable under right multiplication by $x,y$ and so equals $D$.
\end{proof}

\begin{proof}[Proof of Corollary~\ref{cor:common}]
Let $D=F(S)\in\mathcal W$ with $F=Z(D)$. By Corollaries~\ref{cor:subring} and~\ref{thm:intro-countable},
$$
 D\in\mathcal C\quad\text{if }|S|<\aleph_0
 \qquad\text{and}\qquad D\in\mathcal S\quad\text{if }|S|\le\aleph_0.
$$
Since $F(x)$ is commutative, all four lower bounds follow.

Take $d=\ell^2$ in the last assertion of Theorem~\ref{thD}. Then $D=F[x,y]\in\mathcal A\setminus\mathcal W$ by \eqref{classes}. We use this same $F$ below.

Extending scalars to $F$ in $A_i\otimes_{k_i}k_{i+1}\hookrightarrow A_{i+1}$, we obtain $B_i\hookrightarrow B_{i+1}$. In the direct limit $B=\bigcup_i B_i$,
$$
 F\subseteq Z(B)\cap B_i\subseteq Z(B_i)=F
 \qquad\text{and}\qquad [B_i:F]=M_i^2\longrightarrow\infty .
$$
Thus $Z(B)=F$ and $B\in\mathcal L\setminus\mathcal C$. As $F$ is countable, so is $B$.

In Proposition~\ref{prop:binary}\textup{(b)} take $k=F$ and $r=\ell$. Then $D_q\in\mathcal W\setminus\mathcal S$, $Z(D_q)=F$ and $|I|=\aleph_1$. For the countable set $I_0$ of eventually zero sequences put $D_0=F(x_s\mid s\in I_0)$. For each $s\in I_0$ the sequences $t_j$ in the proof of the proposition belong to $I_0$, so the same argument shows that $Z(D_0)=F$. Since $\ord(q_{st_j})=\ell^j$, it follows from Theorem~\ref{thm:criterion} and Corollary~\ref{thm:intro-countable} that $D_0\in\mathcal S\setminus\mathcal L$.
\end{proof}

\Needspace{36\baselineskip}
\phantomsection


\addcontentsline{toc}{section}{References}
\begin{thebibliography}{DBH}
\small
\setlength{\itemsep}{2pt plus 1pt minus 1pt}

\bibitem[C]{Cohn}
P.~M.~Cohn, \emph{Skew Fields: Theory of General Division Rings}, Encyclopedia of Mathematics and its Applications, vol.~57, Cambridge University Press, Cambridge, 1995.

\bibitem[DBH]{DeoBienHai}
T.~T.~Deo, M.~H.~Bien and B.~X.~Hai, \href{https://doi.org/10.1007/s40306-018-0292-x}{\emph{On weakly locally finite division rings}}, Acta Math. Vietnam. \textbf{44} (2019), 553--569. Numbering as in \href{https://arxiv.org/abs/1510.08711v2}{arXiv:1510.08711v2}.

\bibitem[D]{Draxl}
P.~K.~Draxl, \emph{Skew Fields}, London Mathematical Society Lecture Note Series, vol.~81, Cambridge University Press, Cambridge, 1983.

\bibitem[HK]{HaiKhanh}
B.~X.~Hai and H.~V.~Khanh, \href{https://doi.org/10.1007/s40306-021-00429-y}{\emph{Multiplicative subgroups in weakly locally finite division rings}}, Acta Math. Vietnam. \textbf{46} (2021), 779--794. Numbering as in \href{https://arxiv.org/abs/2011.01905v1}{arXiv:2011.01905v1}.

\bibitem[K]{Thesis}
H.~V.~Khanh, \emph{Maximal subgroups of skew linear groups}, Ph.D. thesis, University of Science, Vietnam National University Ho Chi Minh City, 2021.

\bibitem[Ku]{Kurosh}
A.~Kurosch, \href{https://www.mathnet.ru/eng/im3832}{\emph{Ringtheoretische Probleme, die mit dem Burnsideschen Problem \"uber periodische Gruppen in Zusammenhang stehen}}, Izv. Akad. Nauk SSSR Ser. Mat. \textbf{5} (1941), 233--240 (in Russian).

\bibitem[L]{Lam}
T.~Y.~Lam, \emph{A First Course in Noncommutative Rings}, 2nd ed., Graduate Texts in Mathematics, vol.~131, Springer, New York, 2001.

\bibitem[MW]{McConnellWadsworth}
J.~C.~McConnell and A.~R.~Wadsworth, \emph{Locally PI but not PI division rings of arbitrary GK-dimension}, \href{https://arxiv.org/abs/1803.09423}{arXiv:1803.09423}, 2018.

\bibitem[O]{OpenAI}
OpenAI, \href{https://github.com/openai/math/tree/main/preprints/A-Counterexample-to-Kuroshs-Division-Ring-Problem-September-23-2026}{\emph{A counterexample to Kurosh's division-ring problem}}, preprint, 23 September 2026.

\bibitem[SW]{SW}
M.~Shirvani and B.~A.~F.~Wehrfritz, \emph{Skew Linear Groups}, Cambridge University Press, Cambridge, 1986.

\bibitem[S1]{StewartThesis}
I.~A.~Stewart, \emph{Locally supersoluble skew linear groups}, Ph.D. thesis, Queen Mary College, University of London, 1986.

\bibitem[S2]{Stewart1987a}
I.~A.~Stewart, \emph{Supersolubility in certain skew linear groups}, J.~London Math. Soc. (2) \textbf{35} (1987), 91--97.

\bibitem[S3]{Stewart1987b}
I.~A.~Stewart, \emph{Hypercentrality and hypercyclicity in skew linear groups}, Arch. Math. (Basel) \textbf{49} (1987), 277--280.

\bibitem[S4]{Stewart1987c}
I.~A.~Stewart, \emph{The paraheight of certain skew linear groups}, Arch. Math. (Basel) \textbf{48} (1987), 208--212.

\bibitem[SP]{Stacks}
The Stacks Project Authors, \href{https://stacks.math.columbia.edu/}{\emph{The Stacks Project}}, Chapters~9--11.

\bibitem[TW]{TW}
J.-P.~Tignol and A.~R.~Wadsworth, \emph{Value Functions on Simple Algebras, and Associated Graded Rings}, Springer Monographs in Mathematics, Springer, Cham, 2015.

\bibitem[Z]{Zelmanov}
E.~Zelmanov, \emph{Some open problems in the theory of infinite dimensional algebras}, J.~Korean Math. Soc. \textbf{44} (2007), 1185--1195.

\end{thebibliography}
\end{document}